\documentclass[preprint, 11pt,a4paper]{elsarticle}
\usepackage{amsfonts}
\usepackage[numbers]{natbib}
\usepackage{enumerate}
\usepackage{nicefrac}
\usepackage{mathrsfs}
\usepackage[utf8]{inputenc}
\usepackage[english]{babel}
\usepackage{lineno}
\usepackage{caption}
\usepackage{amsmath,amssymb,amscd} 
\usepackage{amsthm} 
\usepackage{cancel}
\usepackage{mathtools}
\usepackage{adjustbox}
\usepackage{multirow}
\usepackage{microtype}
\usepackage{comment}
\usepackage{mathbbol}
\usepackage[linesnumbered,ruled,vlined]{algorithm2e}
\usepackage{doi}
\usepackage[table]{xcolor}        
\definecolor{lumpgray}{gray}{0.9}
\usepackage{tikz}
\usetikzlibrary{decorations.markings,arrows.meta}

\newtheorem{theorem}{Theorem}[section]
\newtheorem{lemma}[theorem]{Lemma}
\newtheorem{prop}[theorem]{Proposition}
\newtheorem{defn}[theorem]{Definition}
\newtheorem{cor}[theorem]{Corollary}

\newtheorem{ex}[theorem]{Example}

\newcommand{\T}{\mathcal{T}}
\newcommand{\underlineT }{\underline{T}}
\newcommand{\overlineT}{\overline{T}}

\newcommand{\ulr}{\underline{r}}
\newcommand{\olr}{\overline{r}}
\newcommand{\ulh}{\underline{h}}
\newcommand{\olh}{\overline{h}}
\newcommand{\X}{\mathcal{X}}

\newcommand{\N}{\mathbb{N}}
\newcommand{\R}{\mathbb{R}}

\newcommand{\one}{\mathbb{1}}
\newcommand{\PP}{\mathbb{P}}

\newcommand{\C}{\mathcal{C}}
\newcommand{\D}{\mathcal{D}}

\newcommand{\F}{\mathcal{F}}

\newcommand{\LL}{\mathcal{L}}
\newcommand{\Pcal}{\mathcal{P}}

\newcommand{\EE}{\mathbb{E}}

\newcommand{\ulc}{\underline{c}}
\newcommand{\olc}{\overline{c}}
\newcommand{\ulpi}{\underline{\pi}}
\newcommand{\olpi}{\overline{\pi}}

\newcommand{\lowereach}{ \rightharpoondown 
  }
  \newcommand{\ch}{\operatorname{co}}

\DeclareMathOperator*{\argmax}{argmax}

\journal{International Journal of Approximate Reasoning}

\begin{document}

\begin{frontmatter}

\title{Lower and Upper Stationary Distributions and the Limit Behaviour of Imprecise Markov Chains}

\author{Marco Sangalli\corref{cor1}}
\ead{m.sangalli@tue.nl}
\author{Erik Quaeghebeur}
\author{Thomas Krak}

\cortext[cor1]{Corresponding Author}

\affiliation{organization={Uncertainty in AI, Eindhoven University of Technology},
            city={Eindhoven},
            country={Netherlands}}

\begin{abstract} 
This paper studies lower and upper stationary distributions and the limit behaviour of imprecise Markov chains. We model uncertainty with a compact convex set of transition matrices with separately specified rows, and consider three different types of imprecise processes associated with it.  
For irreducible sets of transition matrices, we define the lower and upper stationary distributions as the stationary distributions of the transition matrices that minimise or maximise the expectation of a target function. 
We prove that for indicator functions these quantities are exactly the reciprocals of the upper and lower expected return times, which yields a practical computation route via hitting-time calculations.
We link lower and upper stationary distributions with the limit behaviour of imprecise Markov chains: we show that for irreducible sets, the lower and upper Cesàro averages converge to the lower and upper stationary distributions, and under regularity the same holds for the limit of lower and upper marginal distributions of homogeneous processes. 
These quantities can be bounded using the lower and upper stationary distributions of individual states, which define a probability interval that outer-approximates the set of all stationary distributions. To refine this probability interval, we introduce lumping of states for discrete-time imprecise Markov chains and show that the lower and upper stationary distributions of a lumped chain can improve the bounds on the original state space for a general function. 
Numerical experiments on randomly generated imprecise Markov chains show that lumping tightens the probability-interval bound, while the lumped bound remains considerably cheaper to compute than the exact value.
\end{abstract}


\end{frontmatter}

\section{Introduction}
Markov chains are one of the most widely used tools for modelling stochastic evolution in discrete time. In the precise setting, a single transition matrix determines the dynamics of a homogeneous Markov chain, and its limiting properties can be characterised through the stationary distribution. This distribution plays a central role in both theory and applications: it describes the asymptotic occupation frequencies of states, is linked to expected return times, and provides a description of the chain’s long-term behaviour. However, in many realistic situations the exact transition probabilities are not known with precision. Instead, one often only has partial information, interval estimates, or a family of plausible transition models. In such cases, a single transition matrix is no longer an adequate description, and one is naturally led to the framework of imprecise Markov chains (IMCs)~\cite{DeCooman2009, hartfiel_seneta_1994, skulj2009discrete, SkuljHable2013}.

Imprecise Markov chains model uncertainty by replacing one stochastic matrix with a compact and convex set $\T$ of transition matrices, typically assumed to have separately specified rows~\cite{DeCooman2009, deCooman2016, krak2019hitting}. This framework allows one to distinguish between different classes of modelling assumptions: homogeneous Markov chains with a fixed matrix from the set $\T$, non-homogeneous chains whose transition matrix may vary over time within $\T$, and more general non-Markov non-homogeneous processes that are locally compatible with $\T$. Inference in this setting is expressed through lower and upper expectations representing the infimum and supremum over all admissible models, and these may differ depending on the type of IMC considered. 

A fundamental question is how to characterise the long-term behaviour of such models. In the precise case, this role is played by the stationary distribution. For an irreducible Markov chain, the stationary distribution is closely related to return times through Kac’s lemma~\cite{kac1947recurrence}: the stationary distribution of a state is the reciprocal of its expected return time. To extend this perspective to the imprecise setting, one may ask which transition matrices in $\T$ minimise or maximise the stationary distribution. 
In general, no single stationary distribution minimises or maximises the stationary mass of every state simultaneously. Instead, we fix a target function $f\in\R^\X$ and consider the stationary distributions that minimise or maximise its expectation, which we call lower and upper stationary distributions.

The first contribution of the paper is to use lower and upper expected return times for imprecise Markov chains to characterise and compute lower and upper stationary distributions. 
The first result we find is that the lower and upper return times do not depend on the type of IMC considered: they are intrinsic to the set of admissible transition matrices. 
This makes them particularly valuable as robust descriptors of the long-term behaviour of the chain. 
Secondly, we find that the lower (resp. upper) stationary distributions for indicator functions are exactly the reciprocals of the corresponding upper (resp. lower) expected return times, thereby recovering in the imprecise framework the same structural link between stationarity and recurrence that holds in the precise setting.
Finally, lower and upper stationary distributions for indicator functions are easily computable by adapting Krak's algorithms~\cite{krak2021comphit} for lower and upper hitting times.

The second contribution concerns the limit behaviour of imprecise Markov chains. 
For a classical irreducible Markov chain, Cesàro averages converge to the stationary distribution, and under aperiodicity, the marginal distributions converge to the same limit. We prove that an analogous statement holds for imprecise Markov chains: for an irreducible set of transition matrices, the lower and upper Cesàro averages converge to the lower and upper stationary distributions, respectively. 
T'Joens and De Bock~\cite{tjoens2021average} showed that the limits of lower and upper Cesàro averages coincide across all three classes of imprecise Markov chains. Therefore, the lower and upper stationary distributions are robust descriptors of the asymptotic behaviour of the imprecise chain regardless of the type of processes modelled. 
Moreover, for the IMC containing only homogeneous processes and under the additional assumption of aperiodicity, lower and upper stationary distributions coincide with the limit of lower and upper marginal distributions. This limit is not robust across different classes of IMCs, as different classes induced by the same set $\T$ may yield different limiting values.  Example~\ref{ex:withreg_stilldiff} illustrates this.

For indicator functions, lower and upper stationary distributions can be efficiently computed using an adaptation of Krak's algorithms~\cite{krak2021comphit}, but the same is not true for an arbitrary function $f\in \R^\X$. For such a function, we bound its lower and upper stationary distributions using those associated with individual states.
In particular, the lower and upper stationary distributions determine a probability interval $\Upsilon$ that contains the set $\Pi$ of all stationary distributions associated with matrices in $\T$. Since $\Pi \subseteq \Upsilon$, solving the same optimisation problem over $\Upsilon$ instead of $\Pi$ yields a natural bound that is easy to compute.
However, this bound can be far from the exact value when $\Upsilon$ is much larger than $\Pi$. 

To tighten it, we introduce the lumping of states for discrete-time imprecise Markov chains.  
In the classical precise setting~\cite{kemeny1976finite}, very few processes are lumpable, since all states within a lump must have the same transition probabilities towards each lump of the partition $\LL$. 
In the imprecise setting, by contrast, every process is lumpable: when merging states into a lump, we do not require them to have the same probability of moving to another lump, but simply take the convex hull of their (possibly different) credal sets. This naturally gives birth to a set of transition matrices $\widetilde \T$ on the lumped state space.
The set of stationary distributions associated with transition matrices $\widetilde \T$ has the valuable property of also containing every distribution in $\Pi$, once each distribution is projected onto the lumped state space by summing the stationary probabilities of the states within each lump. Therefore, we can use this lumped set of transition matrices to refine the probability interval $\Upsilon$: the sum of the stationary probabilities of each lump must lie between the lower and upper stationary distribution of the corresponding state in the lumped state space. In the example where the original bound fails to approximate the lower stationary distribution (Example~\ref{ex:badapprox}), this refinement recovers the exact value with only two additional linear constraints.

Finally, we evaluate our bound numerically on randomly generated IMCs, building on the setup of Sangalli et al.~\cite{sangalli2026computing}.
We compare the bound obtained by lumping states with the probability-interval bound and with the exact value of the lower stationary distribution, across chains of different sizes and densities. Lumping consistently tightens the bound and closes roughly a quarter of the gap between the probability-interval bound and the true value; this improvement tends to grow with the density of the graph, that is, precisely where the probability-interval bound is least accurate. At the same time, the bound remains considerably cheaper to compute than the exact value, being between $7$ and $17$ times faster in our experiments. Moreover, most of its computational cost does not depend on the target function $f$, so it can be computed once and reused whenever the same IMC is evaluated against many functions, for example, to bound the stationary probabilities of several events or the stationary expectations of several reward functions.

The remainder of the paper is organised as follows. Section~\ref{sec:preli} recalls the necessary background on discrete-time Markov chains, expected hitting and return times, stationary distributions, and imprecise Markov chains. Section~\ref{sec:imprecisestationarydistr} introduces lower and upper return times, defines lower and upper stationary distributions, and establishes their exact relationship through hitting-time identities. Section~\ref{sec:limitbehav} studies the limit behaviour of imprecise Markov chains, proving convergence results for Cesàro averages and, under regularity, for the marginal distributions themselves. 
Section~\ref{sec:lumpability} presents the concept of lumpability for discrete-time imprecise Markov chains and uses it to tighten the bounds on lower and upper stationary distributions. 
Section~\ref{sec:numericalexp} presents numerical experiments that assess the accuracy of the proposed bounds for lower and upper stationary distributions.
The paper concludes by summarising the main findings and outlining directions for future work in Section~\ref{sec:conc}.

\section{Preliminaries}\label{sec:preli}
\subsection{Stochastic processes and Markov chains}
Let $\N$ denote the set of positive integers and define $\N_0 \coloneqq \N \cup \{0\}$. Let $\X$ be a finite discrete set with cardinality $N \in \N$, let $2^\X$ be its power set, and let $\Delta(\X)$ denote the set of all probability mass functions on $\X$, i.e. the $(N-1)$-dimensional simplex. We fix an arbitrary ordering over $\X$ so that we can identify functions in $\R^\X$ and $N$-dimensional vectors. Unless stated otherwise, all vectors are column vectors.
Let
\begin{equation*}
\Omega \coloneqq \X^{\N_0} = \{(x_0,x_1,\ldots) : x_n \in \X,\ n \in \N_0\},
\end{equation*}
be the set of all possible infinite paths on $\X$.
We equip it with the product $\sigma$-algebra $\F \coloneqq (2^\X)^{\otimes \N_0}$, i.e. the $\sigma$-algebra generated by cylinder sets, which are sets obtained by fixing the values of the process at finitely many times while leaving all other coordinates arbitrary~\cite{Kallenberg2002}.

A stochastic process $(X_n)_{n\in \N_0}$ is a family of random variables
\begin{equation*}
X_n : (\Omega,\F) \to (\X,2^\X),
\end{equation*}
defined by $X_n(\omega) = \omega(n)$ for all $\omega\in \Omega$ and $n\in \N_0$.
We denote by $\PP_X$ the probability measure on $(\Omega,\F)$ that represents the law of the process $(X_n)_{n\in \N_0}$.
For $n\in\N_0$, we write $X_{0:n}\coloneqq(X_0,\dots,X_n)$ and, for $x_0,\dots,x_n\in\X$, $x_{0:n}\coloneqq(x_0,\dots,x_n)$.
For every $n\in\N_0$ and every $x_{0:n}\in\X^{n+1}$ with $\PP_X(X_{0:n}=x_{0:n})>0$, we write
\begin{equation*}
\PP_X(\cdot\mid x_{0:n}) \coloneqq \PP_X(X_{n+1}=\cdot\mid X_{0:n}=x_{0:n}) \in \Delta(\X)
\end{equation*}
for the conditional distribution of $X_{n+1}$ given $X_{0:n}=x_{0:n}$.

A stochastic process $(X_n)_{n\in \N_0}$ is said to be a \textit{Markov chain} if
\begin{equation}\label{eq:markov}
\PP_X(X_{n+1}=x_{n+1}\mid x_{0:n})=\PP_X(X_{n+1}=x_{n+1}\mid X_n=x_n),
\end{equation}
for all $n\in\N_0$ and all $x_{0:n+1}\in\X^{n+2}$ with $\PP_X(X_{0:n}=x_{0:n})>0$.
A Markov chain is said to be (time-)\textit{homogeneous} if there exists a stochastic matrix $T\in\R^{N\times N}$ such that
\begin{equation}\label{eq:homogeneous}
\PP_X(X_{n+1}=x_{n+1}\mid x_{0:n})=T(x_n,x_{n+1}),
\end{equation}
for all $n\in\N_0$ and all $x_{0:n+1}\in\X^{n+2}$~\cite{kemeny1976finite, norrisbook1997markov, levin2009markov}.
The matrix $T$ is called the \textit{transition matrix} of the homogeneous Markov chain, and its entry $T(x,y)$ is the probability of moving from $x$ to $y$ in one step.
Together with the initial distribution of $X_0$, the transition matrix uniquely determines the law of the entire homogeneous Markov chain~\cite{Kallenberg2002, norrisbook1997markov}. For this reason, transition matrices are often used as the canonical parametrisation of homogeneous Markov chains.

\subsection{Expected hitting times and return times}
Let $(X_n)_{n\in \N_0}$ be a homogeneous Markov chain with transition matrix $T$ and fix a target set of states $A\subset \X$. The \textit{hitting time} $\tau_A:(\Omega,\F) \to \N_0\cup\{+\infty\}$ is the random variable defined as
\begin{equation}
    \tau_A(\omega)\coloneqq \inf\{n\in \N_0 \mid X_n(\omega)\in A\},
\end{equation}
where $\inf \emptyset = + \infty$.
Conditioned on the chain starting at $x\in\X$, the \emph{expected hitting time} of $A$ under $T$ is the vector $h^T_A\in [0,+\infty]^\X$ given by~\cite{norrisbook1997markov, krak2019hitting}
\begin{equation}
  h^T_A(x):=\EE_{\PP_X}\bigl[\tau_A \mid X_0=x\bigr],
\end{equation}
for all $x\in \X$.
The vector $h^{T}_A$ is the minimal nonnegative solution of a linear system~\cite[{Theorem 1.3.5}]{norrisbook1997markov}
\begin{equation}\label{eq:system_hittingtimes}
\begin{cases}
    h^T_A(x)=0&\text{if $x\in A$,}\\
     h^T_A(x)=1+\sum\limits_{y\in \X}T(x,y)h^T_A(y)&\text{if $x\notin A$.}
\end{cases}
\end{equation} 

 Define the \textit{return time} $\rho:(\Omega,\F) \to \N\cup\{+\infty\}$ as
\begin{equation}
    \rho(\omega) \coloneqq \inf\{n\in \N \mid X_n(\omega)=X_0(\omega)\},
\end{equation}
and the \textit{expected return time} as $r^T(x)\coloneqq \EE_{\PP_X}[\rho\mid X_0=x]$ for all $x\in \X$. The following result establishes that expected hitting times and return times are closely related.
\begin{lemma}\label{lemma:returnandhittingtime_precise}
    Let $(X_n)_{n\in \N_0}$ be a homogeneous Markov chain with transition matrix $T$. We have 
    \begin{equation}\label{eq:returnandhittingtimes_precise}
        r^T(x)=1+\sum_{y\in \X} T(x,y)h^T_{\{x\}}(y).
    \end{equation}
\end{lemma}
\begin{proof}
    Eq.~\eqref{eq:returnandhittingtimes_precise} is a direct consequence of Theorem 4.4.4 of Kemeny and Snell~\cite{kemeny1976finite}.
\end{proof}
\subsection{Irreducibility and stationary distributions}\label{subsec:statdistr_precise}
Let $(X_n)_{n\in \N_0}$ be a homogeneous Markov chain on $\X$ with transition matrix $T$. We say that $x$ \emph{reaches} $y$ if $T^n(x,y)>0$ for some $n\in \N_0$~\cite{norrisbook1997markov}. Equivalently, $x$ reaches $y$ if there is a path from $x$ to $y$ in the directed graph $G_T\coloneqq(\X,E)$, where $(x,y)\in E$ if and only if $T(x,y)>0$.
If, for all $x,y\in \X$, $x$ reaches $y$ we say that $(X_n)_{n\in \N_0}$ is \emph{irreducible}.
An irreducible homogeneous Markov chain with transition matrix $T$ has a unique \textit{stationary distribution}~\cite[{Corollary~1.17}]{levin2009markov}, that is, a unique probability row vector $\pi^T$ on $\X$ such that\footnote{The superscript in $\pi^T$ indicates the dependence on the matrix $T$; it should not be confused with transposition, which we denote by $^\top$.}
\begin{equation*}
\pi^T = \pi^T T
\quad \text{and} \quad
\sum_{x\in \mathcal{X}} \pi^T(x)=1.
\end{equation*}

We have the following result by Kac~\cite{kac1947recurrence} linking expected return times and the stationary distribution.
\begin{lemma}[Kac's Lemma~\cite{kac1947recurrence}]\label{lemma:kac}
    Let $(X_n)_{n\in \N_0}$ be an irreducible homogeneous Markov chain with transition matrix $T$. For all $x\in \X$ we have
    \begin{equation}\label{eq:kaclemma}
        \pi^T(x)=\frac{1}{r^T(x)}.
    \end{equation}
\end{lemma}

\subsection{Limit behaviour of homogeneous Markov chains}
For an irreducible homogeneous Markov chain, the stationary distribution captures the asymptotic behaviour of the chain. Even when the distribution of the chain does not converge pointwise, its long-run dynamics can still be described through time averages. In this sense, the stationary distribution provides a natural notion of asymptotic stability, since it identifies the proportion of time the chain spends in each state. The following theorem formalises this idea through the Cesàro averages of the transition matrix.
\begin{prop}[{\cite[Theorem~11.11]{grinstead1997introduction}}]\label{prop:ergodictheorem}
    Let $(X_n)_{n\in \N_0}$ be an irreducible homogeneous Markov chain with transition matrix $T$. 
    For all $n\in \N$, define the \textit{Cesàro average} of the transition matrix $T$ as
    \[
    \C_{T,n}\coloneqq \dfrac{1}{n}\sum_{k=0}^{n-1}  T^k.
    \]
    Let $\mu$ be any row-vector distribution on $\X$. Then we have
    \begin{equation}
        \lim_{n\to +\infty}  \mu \C_{T,n}=\pi^T.
    \end{equation}
\end{prop}
For an irreducible Markov chain, the stationary distribution $\pi^T$ need not coincide with the limiting distribution of the chain. In particular, periodic chains may admit a stationary distribution, while the sequence of marginal probabilities fails to converge. We say that a state $x\in \X$ is \textit{aperiodic} if the greatest common divisor of the lengths of all closed walks in $G_T$ starting and ending at $x$ is 1. In other words, $x$ is aperiodic if the period of $x$, that is $d(x)\coloneqq\operatorname{gcd}\{n\in \N : T^n(x,x)>0\}$, is equal to 1. 
We say that a homogeneous Markov chain is aperiodic if all its states are aperiodic, and \textit{regular}\footnote{Other nomenclatures present in the literature are \textit{ergodic}~\cite{Feller1968} and \textit{primitive}~\cite{Seneta1981}.}~\cite{kemeny1976finite} if it is irreducible and aperiodic. The following result states that, under this condition, the probability of being in each state $x$ converges to its stationary probability $\pi^T(x)$, regardless of the initial distribution.
\begin{prop}[{\cite[{Theorem 4.1.6}]{kemeny1976finite}}]\label{prop:preciselimitdistr}
    Let $(X_n)_{n\in \N_0}$ be a regular homogeneous Markov chain with transition matrix $T$. Let $\mu$ be any row-vector distribution on $\X$. Then we have
    \begin{equation}
        \lim_{n\to +\infty} \mu T^n = \pi^T.
    \end{equation}
\end{prop}
We state another key result for regular Markov chains that will prove useful in the following.
\begin{prop}[Wielandt's bound~\cite{WielandtBound1950}]\label{prop:wiela}
    Let $(X_n)_{n\in \N_0}$ be a homogeneous Markov chain on $\X$ with transition matrix $T$, and set $W= (N-1)^2+1$ where $N=|\X|$. Then, $(X_n)_{n\in \N_0}$ is regular if and only if  $T^W(x,y)>0$ for all $x,y\in \X$.
\end{prop}
\subsection{Imprecise Markov chains}
In many real-world applications, when modelling a (precise) stochastic process $X$, the exact law $\PP_X$ of the process is often unknown or partially specified~\cite{walley1991statistical, NilimElGhaoui2005}. 
For that reason, we introduce $\T\subset \R^{N\times N}$, a set of transition matrices on $\X$. Rather than committing to a single transition matrix, $\T$ collects all those that are compatible with our partial knowledge of the process.
We assume that the set $\T$ is nonempty, compact, convex, and with separately specified rows (SSR), i.e. there are sets $\T_x\subseteq\Delta(\X)$, $x\in\X$, such that $\T=\bigtimes_{x\in \X} \T_x$. Each $\T_x$ is then a nonempty, compact and convex set of probability mass functions, that is, a \emph{credal set}~\cite{augustin2014introduction}, which describes our uncertainty about the transition probabilities out of $x$.
Using this set of transition matrices, we introduce three families of stochastic processes that are compatible with $\T$:
\begin{align*}
 \Pcal^\mathrm{H}_\T    &= \bigl\{\PP_X \bigm| \exists T\in\T: \forall n\in\N_0, \forall x_{0:n}: \PP_X(\cdot\mid x_{0:n}) = T(x_n,\cdot)\bigr\};\\
 \Pcal^{\mathrm{NH}}_\T &= \bigl\{\PP_X \bigm| \forall n\in\N_0, \exists T_n\in\T: \forall x_{0:n}:\ \PP_X(\cdot\mid x_{0:n}) = T_n(x_n,\cdot)\bigr\};\\
 \Pcal^{\mathrm{I}}_\T  &= \bigl\{\PP_X \bigm| \forall n\in\N_0, \forall x_{0:n}:\ \PP_X(\cdot\mid x_{0:n}) \in \T_{x_n}\bigr\}.
\end{align*}
The set $\Pcal^\mathrm{H}_\T$ contains all homogeneous Markov chains with transition matrix in $\T$, $\Pcal^{\mathrm{NH}}_\T$ contains all non-homogeneous Markov chains with $(T_n)_{n\in \N_0}\subset \T$, and $\Pcal^\mathrm{I}_\T$ contains all possibly non-Markov non-homogeneous stochastic processes locally compatible with $\T$.
Each of these families is called an \textit{imprecise Markov chain}~\cite{DeCooman2009, hartfiel_seneta_1994}. 
Trivially, we have the following chain of inclusions:
\begin{equation}\label{eq:inclu_IMC}
   \Pcal^\mathrm{H}_\T \subseteq \Pcal^{\mathrm{NH}}_\T \subseteq \Pcal^{\mathrm{I}}_\T.
\end{equation}
Let $\Pcal$ be an imprecise Markov chain. 
Inferences for the imprecise Markov chain $\Pcal$ are described by lower and upper expectations:
\[
\underline{\EE}_\Pcal[\,\cdot\mid \cdot\,] \coloneqq \inf_{\PP\in \Pcal} \EE_\PP[\,\cdot\mid \cdot\,] \quad \text{and} \quad \overline{\EE}_\Pcal[\,\cdot\mid \cdot\,] \coloneqq \sup_{\PP\in \Pcal} \EE_\PP[\,\cdot\mid \cdot\,], 
\]
These inferences are conservative, tight lower and upper bounds on inferences with respect to all stochastic processes in the set \(\Pcal\).

We define the  \textit{lower and upper expected hitting times} for the imprecise Markov chain $\Pcal$ as
\begin{equation*}
    \underline{h}^\Pcal_A (x) \coloneqq \underline{\EE}_\Pcal[\tau_A \mid X_0=x] \quad \text{and} \quad \overline{h}^\Pcal_A (x) \coloneqq \overline{\EE}_\Pcal[\tau_A \mid X_0=x].
\end{equation*}
Krak et al.~\cite{krak2019hitting} showed that, given a set of transition matrices $\T$, lower and upper expected hitting times coincide across all types of imprecise Markov chains.
\begin{prop}[{\cite[{Theorem 12}]{krak2019hitting}}] \label{prop:comunism_hitting}
    Let $\T$ be a set of transition matrices on $\X$. We have
    \begin{equation}\label{eq:comunism_hitting}
\underline{h}^\T_A\coloneqq\underline{h}_A^{\Pcal^\mathrm{H}_\T}=\underline{h}_A^{\Pcal^{\mathrm{NH}}_\T}=\underline{h}_A^{\Pcal^\mathrm{I}_\T} \quad \text{and} \quad \overline{h}^\T_A\coloneqq\overline{h}_A^{\Pcal^\mathrm{H}_\T}=\overline{h}_A^{\Pcal^{\mathrm{NH}}_\T}=\overline{h}_A^{\Pcal^\mathrm{I}_\T}.
\end{equation}
\end{prop}
Since $\T$ is compact convex and has SSR, it is uniquely determined by its lower transition operator, which is the map $\underlineT:\R^\X \to \R^\X$ defined as
\begin{equation}\label{eq:lowertransitionoperator}
    [\underlineT f](x) \coloneqq \inf_{T\in\T} [Tf](x), 
\end{equation}
for all \(f\in \R^{\X}\) and all \(x\in \X\). An equivalent statement holds for the upper transition operator, defined by replacing the infimum with a supremum in Eq. \eqref{eq:lowertransitionoperator}.
This operator is conjugate to the lower transition operator, in the sense that $\overlineT f = -\underlineT(-f)$.

These operators are used to characterise lower and upper expected hitting times. In particular, the vector of lower hitting times is the minimal nonnegative solution of a system of equations~\cite{krak2019hitting, krak2021comphit}:
\begin{equation}\label{eq:chara_hittingtimes_imprecise}
    \underline{h}^\T_A=\one_{A^c}+ \one_{A^c}\cdot \underline{T} \ \underline{h}^\T_A,
\end{equation}
where $\one$ is the indicator function, i.e. $\one_{A^c}(x)=1$ if and only if $x\notin A$. 
A completely analogous characterisation also holds for upper hitting times. We conclude the preliminary section with a proposition that will prove useful later on. 
\begin{prop}\label{rem:indep_target}
    Let $\T$ and $\T'$ be two sets of transition matrices and let $A\subseteq\X$. If $\T_x=\T'_x$ for all $x\in A^c$, then $\ulh^{\T}_A=\ulh^{\T'}_A$ and $\olh^{\T}_A=\olh^{\T'}_A$.
\end{prop}
\begin{proof}
    It follows directly from Eq.~\eqref{eq:chara_hittingtimes_imprecise}, since only the components of the lower and upper transition operators on $A^c$ appear in it.
\end{proof}

\section{Lower and upper stationary distributions}\label{sec:imprecisestationarydistr}
Given a set of transition matrices $\T$, we aim to identify the transition matrix that minimises (or maximises) the stationary distribution $\pi^T(x)$ for a fixed state $x\in \X$. Equivalently, we want to find the transition matrix that yields the smallest (or largest) limiting probability of occupying state $x$. To do so, we introduce the concepts of lower and upper expected return times. 
\subsection{Lower and upper expected return times}
\begin{defn}
Let $\T$ be a set of transition matrices. We define the \textit{lower and upper expected return times}~\cite{deCooman2016, Lopatatzidis2017FirstPassage} as 
\begin{align}
    \ulr^\T(x)\coloneqq\underline{\EE}_{\Pcal^\mathrm{H}_\T}[\rho \mid X_0=x]=\inf_{T\in \T} r^T(x);\label{eq:defn_lowerreturn}\\
    \olr^\T(x)\coloneqq\overline{\EE}_{\Pcal^\mathrm{H}_\T}[\rho \mid X_0=x]=\sup_{T\in \T} r^T(x).\label{eq:defn_upperreturn}
\end{align}
\end{defn}
The following result represents the imprecise version of Lemma~\ref{lemma:returnandhittingtime_precise} and shows that lower and upper return times and hitting times are tightly linked. 
\begin{prop}[{\cite[{Eqs. (27) and (28)}]{deCooman2016}}]\label{prop:returnandhittingtimes_imprecise}
    Let $\T$ be a set of transition matrices. For all $x\in \X$ we have
    \begin{align}
        \ulr^\T(x)&=1+ [\underlineT \  \ulh^\T_{\{x\}}](x); \label{eq:lowerreturn_chara}\\
        \olr^\T(x)&=1+ [\overlineT \  \olh^\T_{\{x\}}](x). \label{eq:upperreturn_chara}
    \end{align}
\end{prop}
\begin{proof}
Eqs.~\eqref{eq:lowerreturn_chara} and \eqref{eq:upperreturn_chara} follow directly from Lemma \ref{lemma:returnandhittingtime_precise} and Proposition \ref{rem:indep_target}.
\end{proof}
Lower and upper return times are defined for the imprecise Markov chain $\Pcal^\mathrm{H}_\T$ containing all homogeneous Markov chains with transition matrix in $\T$. We show that these quantities remain unchanged if the imprecise Markov chain is enlarged to include all non-Markov non-homogeneous processes compatible with $\T$.
\begin{prop}
 The lower and upper return times are the same regardless of the type of imprecise Markov chain considered, i.e.
    \begin{align*}
        \ulr^\T(x)=\underline{\EE}_{\Pcal^\mathrm{H}_\T}[\rho \mid X_0=x]=\underline{\EE}_{\Pcal^{\mathrm{NH}}_\T}[\rho \mid X_0=x]=\underline{\EE}_{\Pcal^\mathrm{I}_\T}[\rho \mid X_0=x],\\
        \olr^\T(x)=\overline{\EE}_{\Pcal^\mathrm{H}_\T}[\rho \mid X_0=x]=\overline{\EE}_{\Pcal^{\mathrm{NH}}_\T}[\rho \mid X_0=x]=\overline{\EE}_{\Pcal^\mathrm{I}_\T}[\rho \mid X_0=x].
    \end{align*}
\end{prop}
\begin{proof}
Fix $x\in\X$ and $\Pcal\in\{\Pcal^{\mathrm{NH}}_\T,\Pcal^{\mathrm{I}}_\T\}$. By Eq.~\eqref{eq:inclu_IMC}, 
\[
\ulr^\Pcal(x)\coloneqq \underline{\EE}_\Pcal[\rho\mid X_0=x]\le\ulr^\T(x),
\]
so it remains to prove the reverse inequality.

Fix $\PP_X\in\Pcal$ with $\PP_X(X_0=x)>0$. Let $\theta:\Omega\to\Omega$ be the shift $\theta(\omega)\coloneqq(\omega(n+1))_{n\in \N_0}$, so that $\rho(\omega)=1+\tau_{\{x\}}(\theta(\omega))$, for all $\omega\in \Omega$ with $\omega(0)=x$.
For every $y\in\X$ with $\PP_X(y\mid x)>0$, the shifted process $(X_{1+n})_{n\in\N_0}$ conditional on $(X_0,X_1)=(x,y)$ starts in $y$ and belongs to $\Pcal$. Since $\tau_{\{x\}}\circ\theta$ is the hitting time of $\{x\}$ for this process, Proposition~\ref{prop:comunism_hitting} yields $\EE_{\PP_X}[\tau_{\{x\}}\circ\theta\mid (X_0,X_1)=(x,y)]\ge\ulh^\T_{\{x\}}(y)$. It follows that
\begin{align*}
    \EE_{\PP_X}[\rho\mid X_0=x] &=1+\sum_{y\in\X}\PP_X(y\mid x)\,\EE_{\PP_X}[\tau_{\{x\}}\circ\theta\mid (X_0,X_1)=(x,y)]\\
&\ge 1+[\underline T\,\ulh^\T_{\{x\}}](x)=\ulr^\T(x),
\end{align*}
where the last equality is Proposition~\ref{prop:returnandhittingtimes_imprecise}.
Taking the infimum over $\PP_X$ concludes the proof; the upper case is analogous.
\end{proof}

\subsection{Definition and imprecise Kac's lemma}\label{subsec:statdistrforIMCs}
As introduced in Section~\ref{subsec:statdistr_precise}, for a precise homogeneous Markov chain with transition matrix $T$, we say that $x$ reaches $y$ if there is a path from $x$ to $y$ on the directed graph $G_T$, or equivalently $T^n(x,y)>0$ for some $n\in \N_0$. Then, if $x$ reaches $y$ for all $x,y\in \X$ the homogeneous Markov chain is irreducible and the stationary distribution is well-defined. To move to the imprecise setting, we use an analogous notion of reachability for imprecise Markov chains. 
\begin{defn}[{\cite[{Definition 3.3}]{sangalli2026computing}}]\label{defn:lowerreach}
    Let $\T$ be a set of transition matrices over $\X$ and let $x,y\in \X$. We say that $x$ lower reaches $y$, denoted by $x\lowereach y$, if for all $T\in \T$ there exists $n\in \N_0$ such that $T^n(x,y)>0$.
\end{defn}
Using this definition, we introduce the concept of irreducibility for sets of transition matrices.
\begin{defn}\label{defn:setirri}
    Let $\T$ be a set of transition matrices over $\X$. We say that $\T$ is irreducible if $x\lowereach y$, for all $x,y\in \X$.
\end{defn}
By definition, if $\T$ is an irreducible set of transition matrices, then every $T\in \T$ is an irreducible transition matrix. To practically check whether a set of transition matrices $\T$ is irreducible, we use an equivalent definition of lower reachability. We know from Sangalli et al.~\cite[{Theorem 3.4}]{sangalli2026computing} that $x\lowereach y$ if and only if $x\in \D_{j^*}$ where  $(\D_j)_{j\in \N_0}$ is a nondecreasing sequence given by $\D_0=\{y\}$ and 
    \begin{equation}\label{eq:LR1}
        \D_{j+1}=\D_j\cup \{z\in \X\setminus \D_j \mid [\underlineT\one_{\D_j}](z)>0\},
    \end{equation}
 and $j^*$ is the first index for which $\D_{j^*}=\D_{j^*+1}$.
 Therefore, checking whether $\T$ is irreducible reduces to running the recursion $(\D_j)_{j\in\N_0}$ once for each $y\in\X$, starting from $\D_0=\{y\}$, and verifying that $\D_{j^*}=\X$.

\begin{lemma}\label{lemma:continuity}
Let $\T$ be an irreducible set of transition matrices. Then the map $T\mapsto\pi^T$ is continuous on $\T$. 
\end{lemma}
\begin{proof}
Let $T$ and $T'$ be irreducible transition matrices. Cho and Meyer~\cite{cho2001comparison} show that
\begin{equation*}
    \|\pi^{T'}-\pi^T\|_1\le \kappa(T)\,\|T'-T\|_\infty,
\end{equation*}
where $\kappa(T)<+\infty$. It follows that the map $T\mapsto\pi^T$ is continuous on $\T$.
\end{proof}
We can  now introduce the concept of lower and upper stationary distributions for imprecise Markov chains.
\begin{defn}
    Let $\T$ be irreducible and let $f\in\R^\X$. A lower stationary distribution associated with $f$ is a stationary distribution $\ulpi^\T_f\in \Pi\coloneqq\{\pi^T : T\in\T\}$ that minimises the expectation of $f$, i.e.
    \begin{equation}
        \ulpi^\T_f(f) = \min_{T\in\T}\pi^T f=\min_{T\in \T} \sum_{x\in\X}\pi^T(x)f(x).
    \end{equation}
    An upper stationary distribution $\olpi^\T_f$ associated with $f$ is defined analogously, with a maximum in place of the minimum. 
    These extrema exist by compactness of $\T$ and Lemma~\ref{lemma:continuity}. 

    For $x\in\X$, we write $\ulpi^\T_x\coloneqq\ulpi^\T_{\one_x}$ and $\olpi^\T_x\coloneqq\olpi^\T_{\one_x}$ for the lower and upper stationary distributions of $x$.
    \end{defn}
The lower stationary distribution need not be unique, but the value $\ulpi^\T_f(f)$ is the same for every choice of the minimiser, and our results only involve this value.
We now show a connection between lower and upper stationary distributions and upper and lower expected return times. This result extends Kac's lemma to the imprecise setting.
\begin{theorem}\label{th:lowerreturn_upperstat}
    Let $\T$ be irreducible and fix $x\in \X$. We have
    \begin{align*}
        \ulpi^\T_x(x)= \dfrac{1}{\olr^\T(x)}\quad \text{and}\quad \olpi^\T_x(x)= \dfrac{1}{\ulr^\T(x)}.
    \end{align*}
\end{theorem}
\begin{proof}
    From Lemma~\ref{lemma:kac}, we have $\pi^T(x)=1/r^T(x)$ for all $T\in \T$. It follows from the definition of lower stationary distribution that
    \begin{align*}
        \ulpi^\T_x(x)&=\inf_{T\in \T} \pi^T(x)=\inf_{T\in \T} \dfrac{1}{r^T(x)}\\&=\dfrac{1}{\sup\limits_{T\in \T}r^T(x)}=\dfrac{1}{\olr^\T(x)}.
    \end{align*}
    Analogously 
    \begin{equation*}
        \olpi^\T_x(x)=\sup_{T\in \T} \pi^T(x)= \dfrac{1}{\inf\limits_{T\in \T} r^T(x)} = \dfrac{1}{\ulr^\T(x)}.
    \end{equation*}
    
\end{proof}
\begin{cor}\label{cor:comp_statdistr}
    Let $\T$ be irreducible and let $x\in \X$. Then
    \begin{align*}
        \ulpi^\T_x(x)= \dfrac{1}{1+ [\overlineT \  \olh^\T_{\{x\}}](x)}\quad \text{and}\quad \olpi^\T_x(x)= \dfrac{1}{1+ [\underlineT \  \ulh^\T_{\{x\}}](x)}.
    \end{align*}
\end{cor}
\begin{proof}
     It follows directly from Proposition \ref{prop:returnandhittingtimes_imprecise} and Theorem \ref{th:lowerreturn_upperstat}.
\end{proof}
\subsection{Computation of lower and upper stationary distributions}
Corollary~\ref{cor:comp_statdistr} indicates that the lower and upper stationary distributions for indicator functions  are easy to compute in practice. In fact, Krak~\cite{krak2021comphit} proposes efficient algorithms to compute lower and upper hitting times, and shows that they converge in very few iterations. 
Algorithm \ref{alg:lowstat} is an adaptation of Krak's algorithm that computes upper return times and the lower stationary distribution associated with a state $x\in \X$.
\begin{algorithm}[h]
\caption{Algorithm for lower stationary distribution of $x$}
\label{alg:lowstat}
\KwIn{State $x\in \X$, irreducible set $\T$, tolerance $\eta\ge 0$.}
Initialise $n=1$, $T_1\in \T$\;
$h_1$ solution of $h_1=\one_{\X\setminus \{x\}} + \one_{\X\setminus \{x\}} \cdot T_1 h_1$\;
\Repeat{$\|h_{n}-h_{n-1}\|_\infty\le\eta$}{
\ForEach{$y \in \X$}{
    $T_{n+1}(y,\cdot) \in \argmax\limits_{T_y\in \T_y}  \sum\limits_{z\in \X} T_y(z)h_n(z) $\;
}
$h_{n+1}$ solution of $h_{n+1}=\one_{\X\setminus \{x\}} + \one_{\X\setminus \{x\}} \cdot T_{n+1} h_{n+1}$\;
$n=n+1$\;
}
$\olh^\T_{\{x\}}=h_n$\;
$\olr^\T(x)=1+ \max\limits_{T_x\in \T_x} \sum\limits_{y\in \X} T_x(y) \olh^\T_{\{x\}} (y) $\;
$\ulpi^\T_x(x)={1}/\olr^\T(x)$\;
\Return{$\ulpi^\T_x(x)$}\;
\end{algorithm}

The computational complexity of this algorithm strongly depends on the structure of the set of transition matrices $\T$. Krak~\cite{krak2021comphit} states that each iteration of the algorithm typically requires at least $\mathcal{O}(N^3)$ time, with the dominant cost coming from the solution of the optimisation problem. The total number of iterations is bounded from above by the number of extreme points of $\T$; however, Krak~\cite{krak2021comphit} has shown empirically that this upper bound is almost never attained and that convergence is usually achieved after only a small number of iterations. The computational cost of the final steps of Algorithm \ref{alg:lowstat} is negligible compared with the iterative phase described above.

In the following section, we show why computing lower and upper stationary distributions is significant, as they are descriptors of the asymptotic behaviour of an imprecise Markov chain.

\section{Limit behaviour of imprecise Markov chains}\label{sec:limitbehav}
For an irreducible homogeneous Markov chain, the limit of Cesàro averages coincides with its stationary distribution. Under the additional assumption of aperiodicity, the stationary distribution is also the limit distribution of the chain. In this section, we study the limit behaviour of imprecise Markov chains and we investigate whether the characterisations that are present in the precise setting extend to the imprecise framework.
\subsection{Cesàro averages}\label{subsec:limitofCesaro}
The following result is a natural generalisation of Proposition \ref{prop:ergodictheorem} to the imprecise setting: for an irreducible set of transition matrices the limit of lower (resp. upper) Cesàro averages equals the lower (resp. upper) stationary distribution.

\begin{theorem}\label{thm:cesaroav}
Let $\T$ be an irreducible set of transition matrices on $\X$.
Let $\mu$ be any row-vector distribution on $\X$ and let $f\in \R^\X$. We define the lower and upper Cesàro averages as
\begin{equation}
    \ulc_n(f)\coloneqq\inf_{T\in \T} \mu \C_{T,n} f  \quad \text{and} \quad   \olc_n(f)\coloneqq\sup_{T\in \T} \mu \C_{T,n} f,
\end{equation}
where $\C_{T,n}=\frac{1}{n}\sum_{k=0}^{n-1} T^k$. 
Then
\begin{align}\label{eq:claimthcesaro_inf}
    \lim_{n\to +\infty} \ulc_n(f) &=\ulpi^\T_f (f),\\
    \lim_{n\to +\infty} \olc_n(f) &= \olpi^\T_f (f) .\label{eq:claimthcesaro_sup}
\end{align}
\end{theorem}
\begin{proof}
We prove Eq.~\eqref{eq:claimthcesaro_inf}; the proof of Eq.~\eqref{eq:claimthcesaro_sup} is completely analogous. 
It suffices to show the following two inequalities:
\begin{enumerate}
    \item[(1)] $\limsup\limits_{n\to+\infty} \ulc_n(f) \le \ulpi^\T_f (f)$,
    \item[(2)] $\liminf\limits_{n\to+\infty} \ulc_n(f) \ge \ulpi^\T_f (f)$.
\end{enumerate}

\noindent\textit{Proof of $(1)$.}
Fix $T\in\mathcal{T}$. For all $n\in \N$ we have $\ulc_n(f)\le \mu \C_{T,n} f$, hence, by Proposition~\ref{prop:ergodictheorem}
\begin{equation*}
\limsup_{n\to+\infty} \ulc_n(f)  \le \lim_{n\to+\infty} \frac{1}{n}\sum_{k=0}^{n-1}\mu T^k f=\pi^T f.   
\end{equation*}
Taking infima over $\T$ on both sides we obtain
\begin{equation*}
    \limsup_{n\to+\infty} \ulc_n(f)\le \ulpi^\T_f (f).
\end{equation*}

\noindent\textit{Proof of $(2)$.}
The map $T\mapsto \mu \C_{T,n} f$ is continuous because it is polynomial in $T$. Since $\T$ is compact, for all $n\in \N$ there exists $\hat{T}_n$ such that 
\[
\mu \C_{\hat{T}_n,n} f =\ulc_n(f) =\inf_{T\in \T} \mu \C_{T,n} f.
\]
Consider the sequence $(\hat{T}_n)_{n\in \N}\subset \T$ and suppose \textit{ex-absurdo} that 
\begin{equation}\label{abshypo}
    \liminf_{n\to +\infty} \mu \C_{\hat{T}_n,n} f<\ulpi^\T_f (f).
\end{equation}
 Then there exists $c< \ulpi^\T_f (f)$ and a subsequence (which we do not relabel) such that  $\mu \C_{\hat{T}_n,n} f \to c$, as $n$ approaches infinity.

Since $\T$ is compact, each sequence has a convergent subsequence. Therefore, we extract a further subsequence $(n_j)_{j\in \N}$ such that $\hat{T}_{n_j}$ converges, and we set $T^*\coloneqq \lim_{j\to+\infty}\hat{T}_{n_j}$.
Since $(\C_{\hat{T}_{n_j}, n_j})_{j\in \N} $ lies in the compact $[0,1]^{\X^2}$, there exists a convergent subsubsequence. Let $(n_{j_\ell})_{\ell\in \N}$ be such that $(\C_{\hat{T}_{n_{j_\ell}}, n_{j_\ell}})_{\ell\in \N}$ converges, and set 
\begin{equation}\label{melone1}
    \C^*\coloneqq \lim_{\ell\to +\infty} \C_{\hat{T}_{n_{j_\ell}}, n_{j_\ell}}.
\end{equation}
It follows that
\begin{equation*}
    \C_{\hat{T}_{n_{j_\ell}}, n_{j_\ell}} \hat{T}_{n_{j_\ell}}  - \C^*T^*= \C_{\hat{T}_{n_{j_\ell}}, n_{j_\ell}}(\hat{T}_{n_{j_\ell}}-T^*)+(\C_{\hat{T}_{n_{j_\ell}}, n_{j_\ell}}-\C^*)T^*
\end{equation*}
and the right-hand side vanishes as $\ell$ approaches infinity. So 
\begin{equation}\label{melone2}
    \lim_{\ell\to + \infty} \C_{\hat{T}_{n_{j_\ell}}, n_{j_\ell}}  \hat{T}_{n_{j_\ell}} = \C^*T^*.
\end{equation}

For each $n\in \N$, it holds that
\begin{align*}
   \C_{\hat{T}_n,n} \hat{T}_n -  \C_{\hat{T}_n,n} &= \left(\frac{1}{n}\sum_{k=0}^{n-1}\hat{T}_n^k\right) \hat{T}_n - \left( \frac{1}{n}\sum_{k=0}^{n-1}\hat{T}_n^k\right)\\
   &=\dfrac{\hat{T}_n^n-I}{n}.
\end{align*}
Therefore 
\begin{equation}\label{melone3}
    \|\C_{\hat{T}_n,n} \hat{T}_n -  \C_{\hat{T}_n,n}\|_{\infty}\le \dfrac{\|\hat{T}^n_n\|_{\infty}+1}{n}\le \dfrac{2}{n} 
\end{equation}
and this vanishes as $n$ approaches infinity. By the triangle inequality,
\begin{align*}
    \|\C^*T^*-\C^*\|_{\infty}&\le \|\C^*T^* - \C_{\hat{T}_{n_{j_\ell}}, n_{j_\ell}}  \hat{T}_{n_{j_\ell}}  \|_{\infty} + \|\C_{\hat{T}_{n_{j_\ell}}, n_{j_\ell}}  \hat{T}_{n_{j_\ell}} - \C_{\hat{T}_{n_{j_\ell}}, n_{j_\ell}}\|_{\infty} \\ & \qquad+ \|\C_{\hat{T}_{n_{j_\ell}}, n_{j_\ell}} - \C^*\|_{\infty}    
\end{align*}
and, by Eqs.~\eqref{melone1}, \eqref{melone2} and \eqref{melone3}, each term of the right-hand side vanishes as $\ell $ approaches infinity.
Therefore
\begin{equation}\label{eq:astartstar}
    \C^*T^* = \C^*.
\end{equation}
Each $\C_{\hat{T}_n,n}$ is a stochastic matrix, being an average of stochastic matrices, and hence so is its limit $\C^*$. By Eq.~\eqref{eq:astartstar}, each row $r$ of $\C^*$ is therefore a probability vector with $rT^*=r$. Since $T^*\in \T$ is irreducible, its stationary distribution is unique, so every row of $\C^*$ equals $\pi^{T^*}$. Consequently,
\begin{equation}
   \lim_{\ell\to + \infty}\mu \C_{\hat{T}_{n_{j_\ell}}, n_{j_\ell}} f = \pi^{T^*} f\ge \ulpi^\T_f (f),
\end{equation}
because $T^*\in \T$.
However, by the choice of the subsequence after Eq.~\eqref{abshypo}, $(\mu \C_{\hat{T}_{n_{j_\ell}}, n_{j_\ell}}f)_{\ell\in \N}$ is a subsubsequence of a sequence converging to $c$, and hence it also converges to $c$. Therefore $\ulpi^\T_f (f)\le\pi^{T^*}f=c<\ulpi^\T_f (f)$, which is a contradiction. We conclude that  
\begin{equation*}
    \liminf\limits_{n\to+\infty} \mu \C_{\hat{T}_n,n} f =\liminf_{n\to +\infty} \ulc_n (f) \ge \ulpi^\T_f (f).
\end{equation*}
\end{proof}
\begin{cor}\label{cor:indicator_cesaro}
Let $\T$ be irreducible and fix $x\in \X$. Then
    \begin{align}
        \lim_{n\to +\infty} \inf_{T\in \T} \dfrac{1}{n}\sum_{k=0}^{n-1} [\mu T^k](x) =\ulpi^\T_x(x)=\dfrac{1}{1+ [\overlineT \  \olh^\T_{\{x\}}](x)},\\
        \lim_{n\to +\infty} \sup_{T\in \T} \dfrac{1}{n}\sum_{k=0}^{n-1} [\mu T^k](x) =\olpi^\T_x(x)=\dfrac{1}{1+ [\underlineT \  \ulh^\T_{\{x\}}](x)}.
    \end{align}
\end{cor}
\begin{proof}
    Corollary~\ref{cor:comp_statdistr} and setting $f=\one_x$ in Theorem~\ref{thm:cesaroav} yield the claim.
\end{proof}
Theorem~\ref{thm:cesaroav} and Corollary~\ref{cor:indicator_cesaro} focus solely on one type of imprecise Markov chain, the one containing all homogeneous Markov chains with transition matrix in $\T$. In particular, Theorem~\ref{thm:cesaroav} states 
\begin{align}
    \lim_{n\to+ \infty}\inf_{T\in \T} \dfrac{1}{n}\sum_{k=0}^{n-1}\mu T^k f & = \lim_{n\to+ \infty}\underline{\EE}_{\Pcal^\mathrm{H}_\T}\left[\dfrac{1}{n} \sum_{k=0}^{n-1} f(X_k)\mid X_0 \sim \mu\right]=\ulpi^\T_f(f).
\end{align}
This result can be extended to all classes of imprecise Markov chains. 
\begin{prop}\label{prop:cesaro_allIMC}
    Let $\T$ be irreducible, let $\mu$ be any row-vector distribution on $\X$, and let $f\in \R^\X$. Then, for all $\Pcal\in \{\Pcal^\mathrm{H}_\T,\Pcal^{\mathrm{NH}}_\T, \Pcal^\mathrm{I}_\T\}$, we have
    \begin{align*}
        \ulpi^\T_f(f)=\lim_{n\to+ \infty}\underline{\EE}_{\Pcal}\left[\dfrac{1}{n} \sum_{k=0}^{n-1} f(X_k) \;\middle|\; X_0 \sim \mu\right],
    \end{align*}
    and analogously for the upper case.
\end{prop}
\begin{proof}
    It follows directly from Theorem~\ref{thm:cesaroav} and T'Joens and De Bock~\cite[Proposition 16]{tjoens2021average}.
\end{proof}
To summarise, we have shown that, if $\T$ is irreducible, the lower (resp. upper) stationary distribution equals the limit of the lower (resp. upper) Cesàro averages, and this limit is the same for every class of imprecise processes. This makes the lower and upper stationary distributions robust and valuable descriptors of the asymptotic behaviour of the imprecise Markov chain, independent of the type of processes modelled.
We now move on to study the behaviour of the limit distribution of imprecise Markov chains.

\subsection{Limit distribution under regularity}
Without additional assumptions on $\T$, the limit of Cesàro averages may differ from the limit distribution of the imprecise chain. 
As in the precise case, there are no guarantees that this limit exists, due to periodicity. 
Moreover, even if the limit exists for some $f\in \R^\X$, it may be different from the lower stationary distribution, as the example below demonstrates.
\begin{ex}\label{ex:noreg_noparty}
Let $\X=\{1,2\}$ be the state space and let $f=\mu=\one_{\{1\}}$. Let the set $\T$ of transition matrices on $\X$ be $\T=\ch(T_1,T_2)$ where
\begin{equation}
    T_1=
    \begin{bmatrix}
    0&1\\
    1&0
    \end{bmatrix},
    \quad
    T_2=
    \begin{bmatrix}
    0&1\\
    \nicefrac{1}{2}&\nicefrac{1}{2}
    \end{bmatrix},
\end{equation}
and where ``$\ch$'' denotes the convex hull operator.
The situation is represented by the following graph:
\begin{center}
    \begin{tikzpicture}[
        xscale=2.1,yscale=2.1,
        every node/.style={draw=black,circle,fill=black!70,inner sep=2pt},
        redNode/.style={draw=red, fill=red!50},
        blueNode/.style={draw=blue, fill=blue!55},
        whiteNode/.style={draw=white, fill=none},
        blackNode/.style={draw=black, fill=black},
        every label/.style={rectangle,fill=none,draw=none},
        every edge/.style={draw,bend right,looseness=0.3,
            postaction={
                decorate,
                decoration={
                    markings,
                    mark=at position 0.8 with {\arrow[#1]{Stealth}}
                }
            }
        }
    ]
        \node[blueNode,label=180:\textbf{1}] (1) at (1.3,55.6) {};
        \node[blueNode,label=300:\textbf{2}] (2) at (2.7,55.6) {};
        \node[whiteNode,label=0:{\large $p\in [0,\nicefrac{1}{2}]$}] (T1) at (3.5,55.6) {};
       
        \path (1) edge[bend right] node[below, draw=none, fill=none] {$1$} (2);
        \path (2) edge[bend right] node[above, draw=none, fill=none, yshift=-7.9pt] {$1-p$} (1);
        \path (2) edge[relative=false,out=15,in=90,min distance=3.5ex] node[above,draw=none, fill=none, yshift=-1pt] {$p$} (2);
    \end{tikzpicture}
    \end{center}
    The value of the lower stationary distribution $\ulpi^\T_1(1)=\inf_{T\in \T} \pi^T(1)$ is achieved by $T_2$ and equals $1/3$. This value is different from the limit of lower marginal distributions. In fact, if $n\in \N$ is odd then $[\underline{T}^n\one_{\{1\}}](1)=0$; the sequence of matrices constantly equal to $T_1$ achieves this infimum. If $n$ is even, i.e. $n=2k$, $k\in \N$, then $[\underline{T}^n\one_{\{1\}}](1) = 2^{-k}$. In fact the alternating sequence $T_1,T_2,T_1,T_2, \dots$ achieves this infimum. Consider
    \begin{equation*}
        S\coloneqq T_1T_2=
        \begin{bmatrix}
            0&1\\
            1&0
        \end{bmatrix}
        \begin{bmatrix}
            0&1\\
            \nicefrac{1}{2}&\nicefrac{1}{2}
        \end{bmatrix}=
        \begin{bmatrix}
            \nicefrac{1}{2}&\nicefrac{1}{2}\\
            0&1
        \end{bmatrix}.
    \end{equation*}
    Since $S$ is upper triangular, the $(1,1)$ entry of its $k$th power is just the $k$th power of the $(1,1)$ entry of $S$, i.e. 
    \begin{equation*}
        (T_1T_2)^k(1,1)=S^k(1,1)=(S(1,1))^k=2^{-k}.
    \end{equation*}
    It follows that 
    \begin{equation}
        \lim_{n\to + \infty} [\underline{T}^n\one_{\{1\}}](1)=
        \lim_{n\to + \infty} 
        \begin{cases}
            0&\text{if $n$ is odd}\\
            2^{-{\nicefrac{n}{2}}}& \text{if $n$ is even}
        \end{cases} \quad =0.
    \end{equation}
    So for non-homogeneous processes the limit of lower marginal distributions exists but differs from the lower stationary distribution $\ulpi^\T_1(1)=1/3$, whereas for homogeneous processes it does not exist at all:
    \begin{equation*}
        \liminf_{n\to+ \infty} \inf_{T\in \T} T^n(1,1)=0 \quad \text{and} \quad \limsup_{n\to+ \infty} \inf_{T\in \T} T^n(1,1)=1/3.
    \end{equation*} \hfill$\diamond$
\end{ex}
As hinted at by Example~\ref{ex:noreg_noparty}, we need stronger hypotheses on the set $\T$ to compare the limit distribution of an imprecise Markov chain with lower and upper stationary distributions. In the following, we consider a set $\T$ that contains only regular transition matrices, i.e. every $T\in \T$ is irreducible and aperiodic.\footnote{A set of regular transition matrices need not be a regular set of transition matrices in the sense of {\v{S}}kulj~\cite{skulj2009discrete}, that is, a set $\T$ such that $\T^n>0$ for some $n\in \N$. 
For instance, every matrix in
\[
\T=\left\{\left(\begin{smallmatrix}0&1/2&1/2\\ p&0&1-p\\ 1/2&1/2&0\end{smallmatrix}\right) : p\in[0,1]\right\}
\]
is regular, but for every $n\in\N$ some product of $n$ matrices in $\T$ has a zero entry.
}

In Section \ref{subsec:limitofCesaro}, we saw that the limit of lower and upper Cesàro averages does not depend on the type of IMC considered. By contrast, even for a set of regular transition matrices, the limit distribution may depend on the type of IMC considered. The following example illustrates this.
\begin{ex}\label{ex:withreg_stilldiff}
    We consider a variation of Example \ref{ex:noreg_noparty}.
    Let $\X=\{1,2\}$ be the state space and let $f=\mu=\one_{\{1\}}$. Let the set of transition matrices on $\X$ be 
    \begin{equation}
        \T\coloneqq\left\{
        T_p=
        \begin{bmatrix}
            0 &1\\
            p& 1-p
        \end{bmatrix}: \frac{1}{4}\le p\le \frac{1}{2}
        \right\}.
    \end{equation}

The situation is represented by the following graph:
\begin{center}
    \begin{tikzpicture}[
        xscale=2.1,yscale=2.1,
        every node/.style={draw=black,circle,fill=black!70,inner sep=2pt},
        redNode/.style={draw=red, fill=red!50},
        blueNode/.style={draw=blue, fill=blue!55},
        whiteNode/.style={draw=white, fill=none},
        blackNode/.style={draw=black, fill=black},
        every label/.style={rectangle,fill=none,draw=none},
        every edge/.style={draw,bend right,looseness=0.3,
            postaction={
                decorate,
                decoration={
                    markings,
                    mark=at position 0.8 with {\arrow[#1]{Stealth}}
                }
            }
        }
    ]
        \node[blueNode,label=180:\textbf{1}] (1) at (1.3,55.6) {};
        \node[blueNode,label=300:\textbf{2}] (2) at (2.7,55.6) {};
        \node[whiteNode,label=0:{\large $p\in [\nicefrac{1}{4}, \nicefrac{1}{2}]$}] (T1) at (3.5,55.6) {};
       
        \path (1) edge[bend right] node[below, draw=none, fill=none] {$1$} (2);
        \path (2) edge[bend right] node[above, draw=none, fill=none, yshift=-1.9pt] {$p$} (1);
        \path (2) edge[relative=false,out=15,in=90,min distance=3.5ex] node[above,draw=none, fill=none, yshift=-5pt] {$1-p$} (2);
    \end{tikzpicture}
    \end{center} 
    We observe that all matrices in $\T$ are regular.
    Moreover, we have 
    \begin{align*}
    \lim_{n\to +\infty} \underline{\EE}_{\Pcal^\mathrm{H}_\T} \left[ \one_{X_n=1}\mid X_0=1\right]&=
        \lim_{n\to +\infty} \inf_{p\in [\nicefrac{1}{4},\nicefrac{1}{2}]}T_p^n(1,1)\\&=\lim_{n\to + \infty} \inf_{p\in [\nicefrac{1}{4},\nicefrac{1}{2}]} \dfrac{p+(-p)^n}{1+p}=\dfrac{1}{5},
    \end{align*}
    where the $n$th power of $T_p$ can be obtained by diagonalising the matrix. On the other hand, we have
    \begin{equation*}
        \lim_{n\to +\infty} \underline{\EE}_{\Pcal^{\mathrm{NH}}_\T} \left[ \one_{X_n=1}\mid X_0=1\right]=\lim_{n\to + \infty} \inf_{\substack{p_1,\dots, p_n\\ p_i\in [\nicefrac{1}{4},\nicefrac{1}{2}]}} [T_{p_1} \cdots T_{p_n}](1,1)=\dfrac{1}{7},
    \end{equation*}
    where the minimising sequence is $T_{\nicefrac{1}{2}}, T_{\nicefrac{1}{4}}, T_{\nicefrac{1}{2}}, T_{\nicefrac{1}{4}},\dots$. Indeed, for any $g\in\R^\X$, the minimum in $[\underline{T}g](2)$ is attained at $p=\nicefrac{1}{4}$ if $g(1)>g(2)$ and at $p=\nicefrac{1}{2}$ otherwise, and $[\underline{T}g](1)-[\underline{T}g](2)=-p\,\big(g(1)-g(2)\big)$; hence, starting from $g=\one_{\{1\}}$, the optimal matrices alternate. Therefore, set
    \begin{equation*}
        S=T_{\nicefrac{1}{2}} T_{\nicefrac{1}{4}}=
        \begin{bmatrix}
            0 &1\\
            \nicefrac{1}{2}& \nicefrac{1}{2}
        \end{bmatrix}
        \begin{bmatrix}
            0 &1\\
            \nicefrac{1}{4}& \nicefrac{3}{4}
        \end{bmatrix}
        =
        \begin{bmatrix}
            \nicefrac{1}{4} &\nicefrac{3}{4}\\
            \nicefrac{1}{8}& \nicefrac{7}{8}
        \end{bmatrix}.
    \end{equation*}
    It follows that
    \begin{equation*}
        \lim_{n\to +\infty} S^n(1,1) = \pi^S(1)=\dfrac{1}{7}.
    \end{equation*}
    \hfill$\diamond$
\end{ex}

In this paper, we focus our analysis of the limit distribution on one type of IMCs, $\Pcal=\Pcal_\T^\mathrm{H}$, that is the one containing all homogeneous Markov chains with transition matrix in $\T$. We leave it to future research to study the limit behaviour of other types of imprecise Markov chains and to link it, under stronger hypotheses, to lower and upper stationary distributions.

We now introduce an important tool: the Dobrushin ergodic coefficient. 
\begin{defn}[\cite{Dobrushin1956}]
    Let $T$ be a stochastic matrix. We define the Dobrushin ergodic coefficient 
    \begin{equation}
        \delta(T)\coloneqq 1- \min_{x,y\in \X} \sum_{z\in \X} \min\{ T(x,z),T(y,z)\}\in [0,1].
    \end{equation}
\end{defn}
Intuitively, ergodic coefficients quantify the contractive power of a transition matrix with respect to a given distance on the space of probability measures. They measure how strongly two distinct distributions are drawn together after one application of the matrix and thereby control the rate at which the chain loses memory of its initial distribution and converges to stationarity. In particular, $\delta(T)<1$ if and only if every two rows of $T$ have overlapping supports, and if $T$ is regular then $\delta(T^n)<1$ for some $n\in\N$.
More precisely, the Dobrushin ergodic coefficient satisfies the following contraction inequality.
\begin{lemma}[\cite{Dobrushin1956}]
\label{lemma_contractionDobru}
     Let $T$ be a stochastic matrix and let $u$ and $v$ be two probability row vectors. Then
    \begin{equation*}
    \|uT-vT\|_1 \le \delta(T)\|u-v\|_1.
\end{equation*}
\end{lemma}

The next result is the imprecise equivalent of Proposition \ref{prop:preciselimitdistr}: under regularity, the limit of lower (resp. upper) marginal distributions equals the lower (resp. upper) stationary distribution.

\begin{theorem}\label{th:gigachad_inhomo}
Let $\X$ be a finite state space with $|\mathcal{X}|=N$ and let $\T$ be a set of regular transition matrices on $\X$. Let $\mu$ be any row-vector distribution on $\X$ and let $f\in \R^\X$. Then
\begin{align}
    \lim_{n\to +\infty} \inf_{T\in \T} \mu T^
    n f =\ulpi^\T_f(f), \label{eq:claiminhomo_inf} \\
    \lim_{n\to +\infty} \sup_{T\in \T} \mu T^
    n f =\olpi^\T_f(f). \label{eq:claiminhomo_sup}
\end{align}
\end{theorem}
\begin{proof}
    We show Eq.~\eqref{eq:claiminhomo_inf}; the proof of Eq.~\eqref{eq:claiminhomo_sup} is analogous. Let $W\coloneqq (N-1)^2+1$. By Proposition~\ref{prop:wiela}, $T^W(x,y)>0$ for all $T\in \T$ and for all $x,y\in \X$.  By compactness of $\T$  and continuity of $T\mapsto \min_{x,y\in \X} T^W(x,y)$ we have 
 \[
 \varepsilon\coloneqq \min_{T\in \T}\min_{x,y} T^{W}(x,y)>0.
 \]
Since $T^W(x,y)\ge \varepsilon$ for all $x,y\in \X$, we have $\delta(T^W)\le 1-N\varepsilon$, for all $T\in \T$. Therefore, we have 
\begin{equation}\label{seneta_contract}
    \|\mu T^W - \pi^T\|_1=\|\mu T^W - \pi^T T^W\|_1\le (1-N\varepsilon) \|\mu - \pi^T\|_1,
\end{equation}
where the last inequality follows from Lemma~\ref{lemma_contractionDobru}.

Write any $n\in \N$ as $n=qW+r$ so that $T^n=(T^W)^q T^r$. 
Then
\begin{align*}
    \|\mu T^n - \pi^T \|_1&=\|\mu T^n - \pi^T T^n\|_1\le \|\mu (T^W)^q - \pi^T (T^W)^q\|_1\\
    &\le (1-N\varepsilon)^q \|\mu - \pi^T\|_1\le 2(1-N\varepsilon)^{\lfloor n/W\rfloor},
\end{align*}
where the first inequality follows from Lemma~\ref{lemma_contractionDobru} applied to $T^r$, the second from applying Eq.~\eqref{seneta_contract} $q$ times, and the last from $\|\mu-\pi^T\|_1\le 2$ and $q=\lfloor n/W\rfloor$.
Then, we have
\[
|\mu T^n f - \pi^T f|\le \|f\|_{\infty} \|\mu T^n - \pi^T\|_1 \le 2\|f\|_{\infty} (1-N\varepsilon)^{\lfloor n/W\rfloor},
\]
where the first inequality follows from H\"older's inequality.
Since this bound holds for all $T\in \T$, we have
\[
\sup_{T\in \T} |\mu T^nf-\pi^Tf|\le 2\|f\|_{\infty}(1-N\varepsilon)^{\lfloor n/W\rfloor}.
\]
We are able to conclude that 
\begin{align*}
\Big| \inf_{T\in\T} \mu T^n f - \inf_{T\in\T}\pi^T f\Big|
&\le \sup_{T\in\T}| \mu T^n f-\pi^T f| \\
&\le  2\|f\|_{\infty}(1-N\varepsilon)^{\lfloor n/W\rfloor},
\end{align*}
and this vanishes as $n$ approaches infinity.
\end{proof}
\begin{cor}\label{cor:indicator_distr}
 Let $\T$ be a set of regular transition matrices and fix $x\in \X$. Then
    \begin{align}
        \lim_{n\to+\infty} \inf_{T\in \T}[\mu T^n](x)=\ulpi^\T_x(x)=\dfrac{1}{1+ [\overlineT \  \olh^\T_{\{x\}}](x)},\\
        \lim_{n\to+\infty} \sup_{T\in \T}[\mu T^n](x)=\olpi^\T_x(x)=\dfrac{1}{1+ [\underlineT \  \ulh^\T_{\{x\}}](x)}.
    \end{align}
\end{cor}
\begin{proof}
    Corollary~\ref{cor:comp_statdistr} and setting $f=\one_x$ in Theorem~\ref{th:gigachad_inhomo} yield the claim.
\end{proof}

\subsection{Bounds for the limit behaviour}
Corollaries \ref{cor:indicator_cesaro} and \ref{cor:indicator_distr} in conjunction with Algorithm \ref{alg:lowstat} give a way to compute the limit behaviour of an imprecise Markov chain using the lower and upper stationary distributions of individual states. These results apply only when $f=\one_x$, for some $x\in \X$. For an arbitrary function $f$ we have the following bound.
\begin{prop}[Outer approximation with probability intervals]\label{prop:probabilityinterval_bound}
    Let $\T$ be an irreducible set of transition matrices on $\X$ and let $f\in \R^\X$. Then
    \begin{equation}\label{eq:bound_f_cesaro}
        \underline{\EE}_{\Upsilon}(f)\coloneqq
       \inf_{p\in \Upsilon} \sum_{x\in \X} f(x) p(x)\le \ulpi^\T_f(f),
    \end{equation}
    where $\Upsilon$ is the probability interval generated by the lower and upper stationary distributions of individual states, i.e. 
    \begin{equation}\label{defn:upsi}
        \Upsilon\coloneqq \{p\in \Delta(\X): \ulpi_x^\T(x)\le p(x) \le \olpi^\T_x(x), \text{ for all $x\in \X$}\}.
    \end{equation} 
    Analogous bounds hold with suprema instead of infima. 
\end{prop}
\begin{proof}
    Let $\Pi=\{\pi^T: T\in \T\}$.
    We have that $\Pi\subseteq \Upsilon$, therefore 
    \begin{equation*}
        \underline{\EE}_{\Upsilon}(f)=\inf_{p\in \Upsilon} \sum_{x\in \X} f(x) p(x)\le \inf_{p\in \Pi} \sum_{x\in \X} f(x) p(x) = \ulpi^\T_f(f),
    \end{equation*}
    which is what we wanted to prove.
\end{proof}
We observe that the structure of the bounds in Proposition \ref{prop:probabilityinterval_bound} allows us to compute an approximation for multiple different functions $f\in \R^\X$ on the same uncertainty model $\T$ in $\mathcal{O}(N\log N)$ time. Since $\ulpi^\T_x(x)$ and $\olpi^\T_x(x)$ do not depend on $f$ for any $x \in \X$, these values can be precomputed and stored. 
The lower-bound approximation is then given by the Choquet integral of $f$ with respect to the lower probability induced by these probability intervals~\cite{decampos1994probability}, whose computation only requires sorting the values of $f$.
This is important in situations where the same set of transition matrices $\T$ is reused repeatedly with different functions $f \in \R^\X$, because the expensive part of the computation is performed only once, after which each new approximation can be obtained efficiently from the same precomputed probability intervals.

We now present an example in which the bound of Proposition~\ref{prop:probabilityinterval_bound} fails to provide an accurate approximation of the lower stationary distribution.
\begin{ex}[Running Example]
\label{ex:badapprox}
    Let $\X=\{1,2,3,4\}$ be the state space and let $f=(1,1,0,0)^\top$. Let $0<\varepsilon<1/4$ and let
    \[
    K\coloneqq\left\{\left(\lambda, \frac{1}{2}-\lambda, \lambda, \frac{1}{2}-\lambda\right): \lambda\in [\varepsilon,1/2-\varepsilon]\right\}.
    \]
    Let the set $\T$ of transition matrices on $\X$ be $\T=K\times K\times K\times K$. Trivially, the set of stationary distributions is itself $\Pi=K$. The lower and upper stationary distributions of individual states are 
    \begin{equation*}
        \underline \pi_i^\T(i)=\varepsilon, \quad \overline \pi_i^\T(i)=1/2-\varepsilon,
    \end{equation*}
    for $i=1,2,3,4$. 
    
    The value of the lower stationary distribution associated with $f$ is 
    \begin{align*}
        \ulpi^\T_f(f) = \inf_{T\in \T} \left(\pi^T(1)+ \pi^T(2)\right)=1/2.
    \end{align*}
    On the other hand, the bound in Proposition~\ref{prop:probabilityinterval_bound} yields
    \begin{equation}
        \underline{\EE}_{\Upsilon}(f)=\inf_{p\in \Upsilon} p^\top f = (\varepsilon, \varepsilon, 1/2-\varepsilon,1/2-\varepsilon) 
        \begin{pmatrix}
            1\\1\\0\\0
        \end{pmatrix} = 2\varepsilon, 
    \end{equation}
    where $\Upsilon=\{p\in \Delta(\X): \varepsilon \le p(i) \le 1/2-\varepsilon,\text{ for $i=1,2,3,4$}\}$.
    \begin{figure}[h!]
        \centering
        \includegraphics[width=\linewidth]{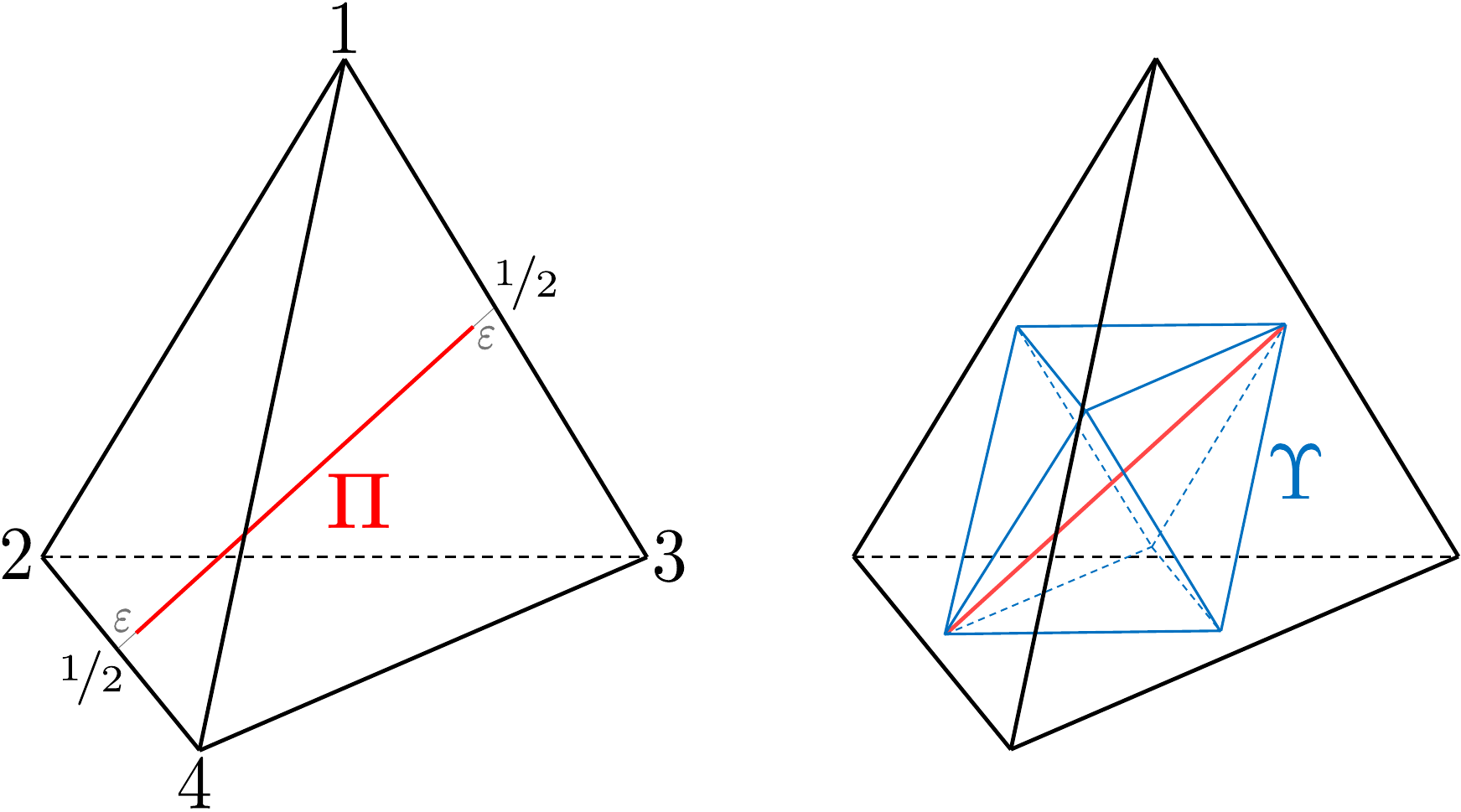}
        \caption{The set of all stationary distributions $\Pi$ (red) and the smallest probability interval $\Upsilon$ (blue) such that $\Pi\subseteq \Upsilon$. The tetrahedron represents the unit 3-dimensional simplex: each point of the tetrahedron uniquely identifies a probability distribution on $\X$ whose coordinates are proportional to the distances between the point and the faces of the tetrahedron.}
        \label{fig:tetrahedron}
    \end{figure}
    \hfill$\diamond$
\end{ex}

The following section introduces a method aimed at improving the bounds of Proposition~\ref{prop:probabilityinterval_bound} for lower and upper stationary distributions. As shown by Example~\ref{ex:badapprox}, the set $\Upsilon$ can be much larger than $\Pi$, the set that contains the stationary distributions of all transition matrices in $\T$. We seek to reduce the size of $\Upsilon$ using a technique that relies on the concept of lumping states.
\section{Lumpability of imprecise Markov chains}\label{sec:lumpability}
The concept of lumpability of a Markov chain has been thoroughly studied. Kemeny and Snell~\cite{kemeny1976finite} define a homogeneous Markov chain with transition matrix $T$ to be \textit{lumpable} with respect to a partition $\LL=\{L_1,\dots, L_m\}$ of the state space $\X$ if 
\[
\sum_{y\in L_j}T(x,y)=\sum_{y\in L_j} T(x',y),
\]
for all $L_i,L_j\in \LL$ and all $x,x'\in L_i$. 
In words, a homogeneous Markov chain is lumpable if for all lumps $L_i$, all states in $L_i$ have the same probability of transitioning to any other lump $L_j$.
This is a very strong condition that very few transition models satisfy. Introducing imprecision allows every (precise or imprecise) model to be lumpable.  
\subsection{Imprecise lumpability}
The concept of lumpability for imprecise Markov chains was previously studied by Erreygers and De Bock~\cite{erreygers2019lumpability} in the continuous-time setting; this paper treats the discrete-time counterpart. 
Some of the findings of this section may be shown by suitably discretising a continuous-time IMC; however, we give self-contained proofs, keeping the discrete-time theory independent of continuous-time machinery.

Let $\T$ be a compact, convex set of transition matrices with separately specified rows on the finite state space $\X$, with $|\X|=N$. Let $\LL=\{L_1,\dots, L_m\}$ be a partition of $\X$, where $m\le N$. We introduce the lumped state space $\widetilde\X:=\{\ell_1,\dots,\ell_m\}$, and define the lumping map $\Lambda^\LL:\X\to\widetilde\X$ as
\[
\Lambda^\LL(x)=\ell_i \text{ for all $ x\in L_i$.}
\]
The state $\ell_i\in \widetilde \X$ represents the lumping of all states in $L_i$. Define for every probability mass function \(p\in\Delta(\X)\) the push-forward \(\Lambda^\LL_{\#}p\in\Delta(\widetilde\X)\) by 
\[ 
[\Lambda^\LL_{\#}p](\ell_i) := p \left((\Lambda^\LL)^{-1} (\ell_i)\right) =\sum_{x\in(\Lambda^\LL)^{-1}(\ell_i)}p(x)=\sum_{x\in L_i}p(x), 
\] 
for all $i=1,\dots,m$.
For a set \(K\subseteq\Delta(\X)\), we write 
\(
\Lambda^\LL_{\#}(K):=\{\Lambda^\LL_{\#}p:\;p\in K\}. 
\) 
For \(\tilde f\in\R^{\widetilde\X}\), the function \(\tilde f\circ\Lambda^\LL\in\R^\X\) is constant on each lump:
\begin{align*}
   [\tilde f\circ\Lambda^\LL](x)=\tilde f(\ell_i) \text{ for all $ x\in L_i$}
\end{align*}
and all $i=1,\dots,m$.
By construction, $[\Lambda^\LL_{\#}p](\tilde f) = p(\tilde f\circ\Lambda^\LL)$ for all $p\in\Delta(\X)$. 

We define the set of transition matrices $\widetilde\T$ on the lumped state space $\widetilde\X$ as
\begin{equation}\label{eq:lumped_partition}
\widetilde\T:=\bigtimes_{i=1}^m \operatorname{co}\left(\bigcup_{x\in L_i}\Lambda^\LL_{\#}(\T_x)\right).
\end{equation}
Since each $\T_x$ is compact and convex, each factor in Eq.~\eqref{eq:lumped_partition} is compact and convex, so $\widetilde\T$ is a compact and convex set of transition matrices on $\widetilde \X$ with separately specified rows. 

The convex hull in Eq.~\eqref{eq:lumped_partition} models ignorance about the current state within a lump: when the lumped process is in $\ell_i$, the original process is in some state of $L_i$, but it is unknown which. Every probabilistic belief about this state, combined with the transition laws allowed at each state of $L_i$, yields a mixture of lumped rows of these states, and the convex hull consists of exactly these combinations.

The lower transition operator $\widetilde{\underlineT}: \R^{\widetilde\X}\to  \R^{\widetilde\X}$ associated with the set $\widetilde\T$ can be obtained directly from $\underlineT$ by setting
\begin{equation}\label{eq:lumped_operator}
    [\widetilde{\underlineT}\tilde f](\ell_i)=\min_{x\in L_i}[\underlineT(\tilde f\circ\Lambda^\LL)](x),\qquad i=1,\dots,m,
\end{equation}
for all $\tilde f\in \R^{\widetilde\X}$~\cite{walley1991statistical, miranda2008survey}.

\subsection{Irreducibility of the lumped model}
We now seek to use this lumped transition model $\widetilde\T$ to improve the bounds for the lower and upper stationary distributions of the original model $\T$. To do so, we need all $\widetilde T\in \widetilde\T$ to be irreducible, so that $\pi^{\widetilde T}$ is well-defined for all $\widetilde T\in \widetilde\T$. However, irreducibility does not carry over from the set $\T$ to the lumped model $\widetilde\T$, as the following example demonstrates.
\begin{ex}\label{ex:nonfusible}
    Let $\X=\{1,2,3\}$ be the state space and let the set of transition matrices on $\X$ be $\T=\{T\}$ where
    \begin{equation*}
        T=
        \left[
\begin{array}{cc|c}
    0 & 1 & 0\\
    0 & 0 & 1\\
    \hline
    1/2 & 0 & 1/2
\end{array}
\right].
    \end{equation*}
    The situation is represented by the following graph.
    \begin{center}
    \begin{tikzpicture}[
        xscale=1.8,yscale=1.8,
        every node/.style={draw=black,circle,fill=black!70,inner sep=2pt},
        redNode/.style={draw=red, fill=red!50},
        blueNode/.style={draw=blue, fill=blue!55},
        blackNode/.style={draw=black, fill=black},
        every label/.style={rectangle,fill=none,draw=none},
        every edge/.style={draw,bend right,looseness=0.3,
            postaction={
                decorate,
                decoration={
                    markings,
                    mark=at position 0.8 with {\arrow[#1]{Stealth}}
                }
            }
        }
    ]
        \node[blueNode,label=180:\textbf{1}] (1) at (2,55) {};
        \node[blueNode,label=90:\textbf{2}] (2) at (2.8,55.6) {};
       \node[blueNode,label=45:\textbf{3}] (3) at (3.6,55) {};
        \path (1) edge[bend left=0] node[above, draw=none, fill=none, xshift=-2pt] {$1$} (2);
        \path (2) edge[bend left=0] node[above, draw=none, fill=none, xshift=2pt] {$1$} (3);
        \path (3) edge[bend right=0] node[below,draw=none, fill=none, yshift=4pt] {$1/2$} (1);
         \path (3) edge[relative=false,out=270,in=345,min distance=3.5ex] node[below,draw=none, fill=none, yshift=4pt] {$1/2$} (3);
    \end{tikzpicture}
    \end{center}
    Every transition matrix in $\T$ is regular because the matrix $T$ is irreducible and aperiodic.
    Let $\LL=\{\{1,2\},\{3\}\}$ and let us construct the lumped set of transition matrices $\widetilde\T$ on $\widetilde\X=\{\ell_1,\ell_2\}$:
    \begin{equation}
        \widetilde\T=\left\{\widetilde T_{\lambda}=
            \begin{bmatrix}
            \lambda & 1-\lambda \\
            1/2 & 1/2
        \end{bmatrix}: \lambda \in [0,1]
        \right\}.
    \end{equation}
    This set of transition matrices is not irreducible since there are transition matrices in $\widetilde\T$, e.g. $\widetilde T_1$, that are not irreducible.
    \hfill$\diamond$
\end{ex}
Example~\ref{ex:nonfusible} shows that irreducibility is not preserved by lumping in general: even if $\T$ is irreducible, the lumped set $\widetilde\T$ may not be. We therefore give the following definition.
\begin{defn}\label{defn:fusible}
Let $\T$ be an irreducible set of transition matrices on $\X$ and let $\LL=\{L_1,\dots,L_m\}$ be a partition of $\X$. We say that $\T$ is \emph{$\LL$-irreducible} if $\widetilde\T$ is irreducible.
\end{defn}
To practically check that $\T$ is $\LL$-irreducible, we
introduce the hypergraph $H(\underlineT)$. We draw a hyperarc from $x\in\X$ to $D\subseteq\X$ if $D\in M(x)$, where
\begin{equation*}
    M(x):=\{D\subseteq\X: [\underlineT\one_{D}](x)>0,\ [\underlineT\one_{D'}](x)=0
    \text{ for all } D'\subset D\}.
\end{equation*}
We write $x\leadsto^{\underlineT}D$ if there is a hyperarc in $H(\underlineT)$ from $x$ to $D$. Using this hypergraph, we start from each lump $L_k$ and grow the set of lumps that reach it for every choice of transition laws.

Fix $k\in\{1,\dots,m\}$ and set $\D_0:=L_k$. Define recursively
\[
\D_j:=\D_{j-1}\cup\bigcup\Bigl\{L_i:\forall
x\in L_i, \exists D \subseteq\D_{j-1}: x\leadsto^{\underlineT}D \Bigr\}.
\]
In words, a lump $L_i$ is added to $\D_{j-1}$ if none of its states can avoid $\D_{j-1}$ in one step with probability one.
Since $\D_{j}\subseteq \D_{j+1}$, the sequence reaches a fixed point $\D_{j^*}=\D_{j^*+1}$ after at most $m-1$ steps. 
\begin{prop}\label{prop:P_irreducible}
The set $\T$ is $\LL$-irreducible if and only if $\D_{j^*}=\X$, for every starting lump $\D_0=L_k$, $k\in\{1,\dots,m\}$.
\end{prop}
\begin{proof}
By definition, $\widetilde\T$ is not irreducible if and only if there exist $\widetilde T\in\widetilde\T$ and a nonempty proper set $\widetilde B\subset\widetilde\X$ that is closed under $\widetilde T$, that is, $[\widetilde T\one_{\widetilde B}](\ell_i)=1$ for all $\ell_i\in\widetilde B$. 
Since $\widetilde\T$ is compact and has SSR, such a $\widetilde T$ exists if and only if $[\overline{\widetilde T}\one_{\widetilde B}](\ell_i)=1$ for all $\ell_i\in\widetilde B$. Let $\mathcal{I}\coloneqq\{i:\ell_i\in\widetilde B\}$ and $B\coloneqq\bigcup_{i\in \mathcal{I}}L_i$, so that $\one_{\widetilde B}\circ\Lambda^\LL=\one_B$. By Eq.~\eqref{eq:lumped_operator} and conjugacy,
\[
[\overline{\widetilde T}\one_{\widetilde B}](\ell_i)=\max_{x\in L_i}[\overline T\one_B](x)=1-\min_{x\in L_i}[\underline T\one_{\X\setminus B}](x)\quad\text{for all } i\in \mathcal{I}.
\]
Therefore, $\T$ is not $\LL$-irreducible if and only if there exists a nonempty proper union of lumps $B=\bigcup_{i\in \mathcal{I}}L_i\subset\X$ such that
\begin{equation}\label{eq:nonfusible}
\min_{x\in L_i}[\underline T\one_{\X\setminus B}](x)=0\quad\text{for all } i\in \mathcal{I}.
\end{equation}

If $\D_{j^*}\neq\X$ for some $k$, then $B\coloneqq\X\setminus\D_{j^*}$ is a nonempty proper union of lumps, and it satisfies Eq.~\eqref{eq:nonfusible} because no lump in $B$ is added to $\D_{j^*}$. Conversely, if there exists $B\subset \X$ that satisfies Eq.~\eqref{eq:nonfusible}, let $\D_0\coloneqq L_k\in \LL$ be such that $L_k\cap B=\emptyset$. Since every lump in $B$ contains a state $x$ with $[\underlineT\one_{\X\setminus B}](x)=0$, no lump in $B$ is ever added to any $\D_j$, so $\D_{j^*}\subseteq\X\setminus B\neq\X$.
\end{proof}
The reason for using the hypergraph, rather than checking the irreducibility of $\widetilde\T$ directly as in Section~\ref{subsec:statdistrforIMCs}, is that $H(\underlineT)$ depends only on $\T$ and not on the partition $\LL$. Once $H(\underlineT)$ is computed, it can be reused to check $\LL$-irreducibility for many different partitions, and each such check reduces to set operations, with no further evaluations of $\underlineT$.

\subsection{Imprecise lumpability and stationary distributions}
We are now able to make use of the previously described lumping technique to study stationary distributions of the lumped model. The following result establishes a connection between stationary distributions of the original model $\T$ and the lumped model $\widetilde\T$.\footnote{This result is the discrete-time analogue of Erreygers and De Bock~\cite[{Theorem 13}]{erreygers2019lumpability}.}
\begin{theorem}\label{th:fuse_inclusion_partition}
Let $\T$ be an irreducible set of transition matrices on $\X$ and let $\LL=\{L_1,\dots,L_m\}$ be a partition of $\X$. Let $\T$ be $\LL$-irreducible, and let $\widetilde\T$ be the
associated set of transition matrices on $\widetilde\X=\{\ell_1,\dots,\ell_m\}$. Define
\[
\Pi:=\{\pi^T:T\in\T\},\qquad \widetilde\Pi:=\{\pi^{\widetilde T}:\widetilde T\in\widetilde\T\}.
\]
Then
\begin{equation}
\Lambda^\LL_{\#}\Pi\subseteq\widetilde\Pi .
\end{equation}
\end{theorem}
\begin{proof}
    Fix an arbitrary $T\in \T$ and let $\tilde \pi := \Lambda^\LL_{\#} \pi^T$. Define the matrix $\widetilde T\in \widetilde\T$ by
    \begin{equation}\label{eq:Ttilde_def_partition}
    \widetilde T(\ell_i,\cdot):=\frac{\sum_{x\in L_i}\pi^T(x)\,\Lambda^\LL_{\#}\big(T(x,\cdot)\big)}{\sum_{x\in L_i}\pi^T(x)}
    \end{equation}
    for all $i\in \{1,\dots,m\}$.
    This is a convex combination of elements of $\Lambda^\LL_{\#}(\T_x)$ with $x\in L_i$, hence $\widetilde T(\ell_i,\cdot)\in\operatorname{co}\big(\bigcup_{x\in L_i}\Lambda^\LL_{\#}(\T_x)\big)$ for all $i=1,\dots, m$.
     To prove the claim, we show that $\tilde \pi$ is the stationary distribution of the matrix $\widetilde T$.
     Fix $j\in\{1,\dots,m\}$. For each $i\in \{1,\dots,m\}$
\begin{align*}
    \tilde\pi(\ell_i)\,\widetilde T(\ell_i,\ell_j) &=\left(\sum_{x\in L_i}\pi^T(x)\right) \frac{\sum_{x\in L_i}\pi^T(x)\sum_{y\in L_j}T(x,y)}{\sum_{x\in L_i}\pi^T(x)}\\
&=\sum_{x\in L_i}\pi^T(x)\sum_{y\in L_j}T(x,y).
\end{align*}
Summing over $i=1,\dots,m$ yields
\begin{align*}
[\tilde\pi\widetilde T](\ell_j)&=\sum_{i=1}^m\tilde\pi(\ell_i)\widetilde  T(\ell_i,\ell_j)
=\sum_{i=1}^m\sum_{x\in L_i}\pi^T(x)\sum_{y\in L_j}T(x,y)\\
&=\sum_{x\in\X}\pi^T(x)\sum_{y\in L_j}T(x,y)
=\sum_{y\in L_j}\sum_{x\in\X}\pi^T(x)T(x,y). 
\end{align*}
Since $\pi^T$ is stationary for $T$, $\sum_{x\in\X}\pi^T(x)T(x,y)=\pi^T(y)$ for every $y$, so
\[
[\tilde\pi\widetilde T](\ell_j)=\sum_{y\in L_j}\pi^T(y)=(\Lambda^\LL_{\#}\pi^T)(\ell_j)=\tilde\pi(\ell_j).
\]
Since $j$ was arbitrary, $\tilde\pi\widetilde T=\tilde\pi$. Moreover, since $T\in \T$ was arbitrary, we obtain $\Lambda^\LL_{\#} \Pi \subseteq \widetilde\Pi$ which is what we wanted to show.
\end{proof}
As stated in Proposition~\ref{prop:probabilityinterval_bound}, the probability interval 
\(
\Upsilon=\{p\in \Delta(\X): \ulpi_x^\T(x)\le p(x) \le \olpi^\T_x(x) \}
\)
is an outer approximation of $\Pi$, the set that contains all stationary distributions of matrices in $\T$. Theorem~\ref{th:fuse_inclusion_partition} allows us to refine this approximation. 
Let $C\subset \X$ with $|C|\ge 2$, let $\mathcal{L}_{C}=\{C\} \cup \{\{x\}: x \in \X\setminus C\}$ be a partition of $\X$, and let $\widetilde\T$ be the lumped set of transition matrices associated with $\mathcal{L}_{C}$, on the lumped state space $\widetilde\X:= \{c\} \cup (\X\setminus C)$. 
Theorem~\ref{th:fuse_inclusion_partition} entails that, if $\T$ is $\mathcal{L}_{C}$-irreducible, the sum of the stationary probabilities of the states in $C$ satisfies 
\begin{equation*}
    \sum_{s\in C} \pi^T(s) \ge \inf_{\widetilde T \in \widetilde\T} \pi^{\widetilde T}(c)=\ulpi^{\widetilde\T}_{c}(c),
\end{equation*}
for all $T\in \T$. Similarly, an analogous inequality holds with $\sup$ in place of $\inf$.
Therefore, the set 
\begin{equation}
    \widetilde\Upsilon := \{p\in \Delta(\X):\underline \pi_x^\T(x)\le p(x) \le \overline \pi^\T_x(x), \underline \pi^{\widetilde\T}_{c}(c)\le \sum_{s\in C}p(s)\le \overline \pi^{\widetilde\T}_{c}(c)\}
\end{equation}
is a tighter outer approximation of $\Pi$, i.e. $\Pi\subseteq \widetilde\Upsilon \subseteq \Upsilon$.\footnote{When several sets $C$ are considered, we write $\widetilde\T_C$ and $\widetilde\Upsilon_C$.} We can continue cutting this set by adding an additional constraint for every subset $C\subset \X$ for which $\T$ is $\LL_C$-irreducible. 

We now reconsider Example~\ref{ex:badapprox} and show how just one additional cut significantly improves the approximation of the lower stationary distribution.
{
\renewcommand{\thetheorem}{4.11}
\begin{ex}[Continued]
\addtocounter{theorem}{-1}
Previously, we found that the value of the lower stationary distribution is $1/2$ while the approximation given by the bound in Proposition~\ref{prop:probabilityinterval_bound} yielded a bound of $2\varepsilon$, for a small $\varepsilon>0$. 

Consider the set $C=\{1,2\}$. The set $\T$ is $\LL_{C}$-irreducible where $\LL_{C}=\{\{1,2\},\{3\}, \{4\}\}$.
   Let us construct the lumped set of transition matrices $\widetilde\T$ on $\widetilde\X= \{c,3,4\}$:
   \begin{equation}
       \widetilde\T=\left\{ 
       \begin{bmatrix}
           1/2&\alpha&1/2-\alpha\\
           1/2&\beta&1/2-\beta\\
           1/2&\gamma&1/2-\gamma
       \end{bmatrix}: \alpha,\beta,\gamma\in [\varepsilon,1/2-\varepsilon]
       \right\}.
   \end{equation}
   The stationary distribution of $\widetilde T \in \widetilde\T$ is $\pi^{\widetilde T}=(1/2, \lambda, 1/2-\lambda)$, $\lambda\in [\varepsilon,1/2-\varepsilon]$, and, in particular, $\pi^{\widetilde T}(c)=1/2$ for all $\widetilde T\in \widetilde \T$. Therefore 
   \begin{equation*}
       \underline \pi^{\widetilde \T}_c (c)=\overline \pi^{\widetilde \T}_c (c)=1/2.
   \end{equation*}
   The improved bound for the lower stationary distribution associated with $f=(1,1,0,0)^\top$ is
   \begin{equation}
       \underline{\EE}_{\widetilde{\Upsilon}}(f)=\inf_{p\in \widetilde \Upsilon} p^\top f = \inf_{a,b\in [\varepsilon,1/2-\varepsilon]}
       (a, 1/2-a, b,1/2-b) 
        \begin{pmatrix}
            1\\1\\0\\0
        \end{pmatrix} = 1/2, 
   \end{equation}
   where $\widetilde \Upsilon= \{p\in \Delta(\X): \varepsilon \le p(i) \le 1/2-\varepsilon\text{ for $i=1,2,3,4$, } p(1)+p(2)=1/2 \}$. Therefore, with just one lumping we are able to obtain the exact value of the lower stationary distribution.
   \begin{figure}[h!]
       \centering
       \includegraphics[width=\linewidth]{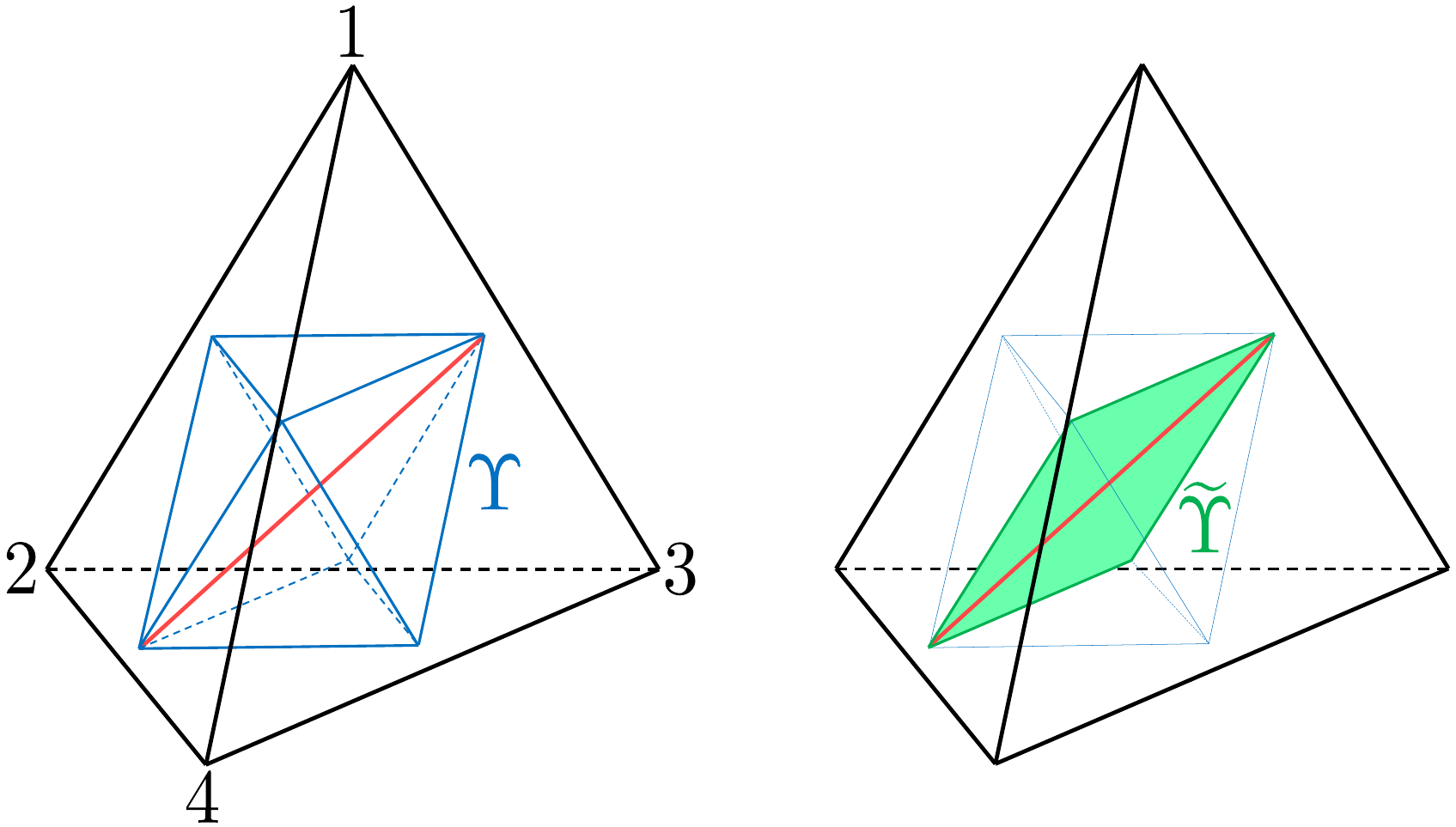}
       \caption{The set of stationary distributions $\Pi$ (red), the probability interval $\Upsilon$ (blue), and the set $\widetilde \Upsilon$ (green) obtained by cutting $\Upsilon$ with the plane $\pi_1+\pi_2=1/2$.}
       \label{fig:tetrahedron_tilde}
   \end{figure}
\end{ex}
}

\subsection{Choice of the states to lump}
The improvement observed in Example~\ref{ex:badapprox} would not have occurred had a different pair of states been lumped. We leave it to the reader to verify that if $C=\{1,4\}$ or $C=\{1,3\}$ the bound for the lower stationary distribution would have been $2\varepsilon$, as for the unlumped case. 
This hints at the fact that the choice of states to lump, i.e. the choice of the hyperplane normal direction, should be done depending on the function $f\in \R^\X$ considered. 
Therefore, let $b\in \{0,1\}^N$ such that $2\le\|b\|_1\le  N-1$ and define $C_b\subset \X$ as 
    \[
    x\in C_b \text{ if and only if $b(x)=1$.}
    \]
We choose to lump the set $C_{b^*_f}$, where 
\begin{equation}\label{eq:rot}
    b^*_f= \argmax_b \frac{b^\top f}{\|b\|_2}.
\end{equation}
Geometrically, the hyperplane with normal direction $b^*_f$ is the most orthogonal to $f$ among the hyperplanes whose normal directions are indicator vectors, since the cosine of the angle between $f$ and $b^*_f$ is maximal.
For instance, if in Example~\ref{ex:badapprox} the function $f$ were $(1,0,0,1)^\top$, then the best states to lump would be $1$ and $4$, yielding the exact value $1/2$ for the lower stationary distribution, and any other pair would give a lesser value. 

Although this is a reasonable rule of thumb, there are examples in which the best states to lump are not the ones determined by the function $f$.
\begin{ex}\label{ex:rot_nonopt}
     Let $\X=\{1,2,3,4,5,6\}$ be the state space and let $f=(2/5,2/5,0,0,1,1)^\top$. Let $0<\varepsilon<1/8$ and let
    \[
    K=\left\{\left(\lambda, \tfrac12-\lambda, \alpha,\beta,\gamma,\delta\right): \lambda,\alpha,\beta,\gamma,\delta\in \left[\varepsilon,\tfrac12-3\varepsilon\right], \alpha+\beta+\gamma+ \delta=\tfrac{1}{2}\right\}.
    \]
    Let the set $\T$ of transition matrices on $\X$ be $\T=K^6$, so that the set of stationary distributions is itself $\Pi=K$.
    The lower stationary distribution associated with $f$ can be computed directly:
    \[
    \ulpi^\T_f(f)=\inf_{T\in \T} \pi^T f = (\lambda, 1/2 - \lambda, 1/2-3\varepsilon, \varepsilon, \varepsilon, \varepsilon) \cdot
    \begin{pmatrix}
        2/5\\2/5\\0\\0\\1\\1
    \end{pmatrix} =
    \frac{1}{5}+ 2\varepsilon.
    \]
    The selection rule in Eq.~\eqref{eq:rot} gives $C_{b^*_f}=\{5,6\}\eqqcolon C_1$: for this lump the objective value is $2/\sqrt{2}=\sqrt{2}$, for $\{1,2,5,6\}$ it is $7/5<\sqrt{2}$, and for any other $C$ it is smaller.
    The lumped set of transition matrices is
    \begin{multline*}
    \widetilde\T_{C_1}=\Bigl\{\bigl(\lambda,\tfrac12-\lambda,\alpha,\beta,\gamma'\bigr): \lambda,\alpha,\beta\in[\varepsilon,\tfrac12-3\varepsilon],\\ \gamma'\in[2\varepsilon,\tfrac12-2\varepsilon],\ \alpha+\beta+\gamma'=\tfrac12\Bigr\}^5.
    \end{multline*}
    It follows that $\ulpi^{ \widetilde \T_{C_1}}_{c} (c)=2\varepsilon$ and $\olpi^{ \widetilde \T_{C_1}}_{c} (c)=1/2-2\varepsilon$, so
    \[
    \widetilde \Upsilon_{C_1}=\left\{p\in\Upsilon: 2\varepsilon\le p(5)+p(6)\le 1/2-2\varepsilon\right\}.
    \]
    Then, the bound for the lower stationary distribution associated with $f$ is
    \[
    \underline{\EE}_{\widetilde \Upsilon_{C_1}}(f)=\inf_{p\in \widetilde \Upsilon_{C_1}} p^{\top} f = (\varepsilon, 3\varepsilon, 1/2-3\varepsilon, 1/2-3\varepsilon, \varepsilon, \varepsilon)
    \begin{pmatrix}
        2/5\\2/5\\0\\0\\1\\1
    \end{pmatrix} = \frac{18}{5}\varepsilon < \frac{1}{5} + 2\varepsilon,
    \]
    for $\varepsilon<1/8$.

    Now consider a different set of states to lump, $C_2=\{1,2\}$.
    The lumped set of transition matrices is
    \[
    \widetilde \T_{C_2}=\left\{\left( \frac{1}{2}, \alpha, \beta, \gamma, \delta\right): \alpha, \beta, \gamma, \delta \in [\varepsilon,1/2 - 3\varepsilon], \alpha+ \beta+ \gamma+\delta=1/2\right\}^5.
    \]
    Then $\ulpi^{ \widetilde \T_{C_2}}_{c} (c)=\olpi^{ \widetilde \T_{C_2}}_{c} (c) = 1/2$, so $\widetilde \Upsilon_{C_2}=\{p\in\Upsilon: p(1)+p(2)=1/2\}$.
    The bound for the lower stationary distribution associated with $f$ becomes 
    \[
    \underline{\EE}_{\widetilde \Upsilon_{C_2}}(f)=\inf_{p\in \widetilde \Upsilon_{C_2}} p^{\top} f = (\lambda, 1/2-\lambda, 1/2-3\varepsilon, \varepsilon, \varepsilon, \varepsilon)
    \begin{pmatrix}
        2/5\\2/5\\0\\0\\1\\1
    \end{pmatrix} = \frac{1}{5} + 2\varepsilon,
    \]
    which is the exact value of the lower stationary distribution. Therefore, even though the hyperplane associated with $C_1$ was more perpendicular to $f$ than $C_2$'s, the latter provides a better bound for the lower stationary distribution.
\end{ex}
Example~\ref{ex:rot_nonopt} shows that the choice of the states to lump cannot rely on $f$ alone, but must also take the geometry of $\T$ into account; how to select these states optimally is left for future work.

\section{Numerical experiments}\label{sec:numericalexp}
We now present the results of numerical experiments aimed at showing how tight the bounds in Proposition \ref{prop:probabilityinterval_bound} are, how much faster it is to compute them instead of the exact value, and how lumping states improves the approximations.
\subsection{Experimental setup}
Our experimental setup is based on that of Sangalli et al.~\cite{sangalli2026computing}, from which it differs in the generation of the underlying graph.
We generate a random directed graph on $\X$, where an edge $x\to y$ represents positive upper probability of transitioning from $x$ to $y$, and we let $N^+(x)\coloneqq\{y\in\X\colon x\to y\}$ denote the out-neighbourhood of $x\in\X$. Let $\sigma$ be a uniformly random permutation of $\X$. To ensure irreducibility, the graph contains the Hamiltonian cycle $\sigma(1)\to\sigma(2)\to\dots\to\sigma(N)\to\sigma(1)$; to ensure aperiodicity, it also contains the edge $\sigma(1)\to\sigma(3)$, which closes a cycle of length $N-1$, coprime with $N$. Every other edge is then added independently in the spirit of the Erd\H{o}s--R\'enyi model~\cite{erdos59random}: edges leaving $x\neq\sigma(1)$ are added with probability $p_\lambda\coloneqq\nicefrac{(\lambda-1)}{(N-1)}$, and edges leaving $\sigma(1)$ with probability $\nicefrac{(\lambda-2)}{(N-2)}$, where $\lambda\in \{1,\dots, N\}$, so that $\mathbb{E}\bigl[|N^+(x)|\bigr]=\lambda$ for all $x\in\X$ and $\lambda\ge 2$.
As in Sangalli et al.~\cite{sangalli2026computing}, we then generate $\T$ row by row as the convex hull of random samples. For each $x\in\X$, we sample $|N^+(x)|$ probability mass functions independently and uniformly at random from the probability simplex $\Delta(N^+(x))$, and let $\T_x$ be the convex hull of their extension to $\X$. Then $\T=\bigtimes_{x\in \X} \T_x$.

To compute the bound for the lower stationary distribution, we proceed in three steps. First, for each state $x \in \X$, we run Algorithm~\ref{alg:lowstat} twice to obtain its lower and upper stationary probabilities. 
Next, we select the states to be lumped: we rank the sets $C_b$ in decreasing order of $b^\top f/\|b\|_2$, so that $C_{b^*_f}$ from Eq.~\eqref{eq:rot} comes first, and lump the first set $C_b$ for which $\T$ is $\LL_{C_b}$-irreducible, which we check with Proposition~\ref{prop:P_irreducible}.
Finally, we compute the value of the lower and upper stationary distributions of the lumped state. These quantities define the set $\widetilde{\Upsilon}$, and the bound is obtained by solving a linear program over $\widetilde{\Upsilon}$.

We compare this value with the lower stationary distribution, $\ulpi^\T_f(f)$,
which we compute by iterating the operator $\underline{R}_f :\R^\X \to \R^\X$ defined as $\underline{R}_f(g) \coloneqq f + \underline{T} g$, starting from $g=\mathbf{0}$.
We divide the $n$th iterate by $n$ and we stop when two successive iterates are closer than $10^{-6}$, in norm 1. This is justified by T'Joens and De Bock~\cite{tjoens2021average}, who show that 
\begin{equation*}
    \lim_{n\to+ \infty}\underline{\EE}_{\Pcal^{\mathrm{NH}}_\T}\left[\dfrac{1}{n} \sum_{k=0}^{n-1} f(X_k)\mid X_0 \right] = \lim_{n\to + \infty} \dfrac{\underline{R}_f^n(\mathbf{0})}{n},  
\end{equation*}
and we know from Theorem~\ref{thm:cesaroav} and Proposition~\ref{prop:cesaro_allIMC} that this limit equals the lower stationary distribution for every starting state $X_0$. 
\subsection{Results}
For $\lambda=1$, no edge is added beyond the Hamiltonian cycle and the edge $\sigma(1)\to\sigma(3)$, so every state other than $\sigma(1)$ has exactly one successor. In this case, $C=\{\sigma(1),\sigma(2)\}$ is the only set for which $\T$ is $\LL_C$-irreducible. The selection rule therefore lumps $\{\sigma(1),\sigma(2)\}$ in every instance. This lumping yielded no improvement in any instance. However, the bound obtained from $\Upsilon$ is already close to the exact value, with an average relative difference of only $0.3\%$, leaving little room for improvement. Moreover, since the graph is sparse, the chains mix slowly, and computing the exact value took on average about $40$ times longer than computing the bound.

\begin{table}[h!]
\centering
\caption{Average relative difference (\%) between the bound on the lower stationary distribution and its true value, see Eq.~\eqref{eq:reldiff}, computed with lumping (left) and without lumping (right, shaded), for each density $\lambda$ and number of states $N$.}
\label{tab:av_gap}
\setlength{\tabcolsep}{2.6pt}
\renewcommand{\arraystretch}{1.15}
\footnotesize
\begin{adjustbox}{max width=\textwidth}
\begin{tabular}{|c|*{8}{r>{\columncolor{lumpgray}}r|}}
\hline
\multirow{2}{*}{$\lambda$} & \multicolumn{16}{c|}{Number of states $N$} \\
\cline{2-17}
 & \multicolumn{2}{c|}{5} & \multicolumn{2}{c|}{6} & \multicolumn{2}{c|}{7} & \multicolumn{2}{c|}{8} & \multicolumn{2}{c|}{9} & \multicolumn{2}{c|}{10} & \multicolumn{2}{c|}{11} & \multicolumn{2}{c|}{12} \\
\hline
 2 & 7.0 & 7.8 & 11.3 & 12.5 & 14.0 & 15.4 & 15.7 & 16.8 & 19.0 & 20.7 & 21.6 & 22.8 & 23.7 & 24.8 & 26.8 & 28.3 \\
\hline
 3 & 10.9 & 13.9 & 16.7 & 19.8 & 19.8 & 23.6 & 22.9 & 26.4 & 27.0 & 30.9 & 28.2 & 32.6 & 31.2 & 34.7 & 32.8 & 37.1 \\
\hline
 4 & 15.0 & 20.8 & 17.3 & 23.3 & 21.8 & 27.8 & 25.3 & 31.4 & 29.3 & 35.5 & 30.4 & 37.0 & 34.3 & 41.1 & 35.7 & 42.5 \\
\hline
 5 & 16.5 & 25.4 & 19.7 & 27.7 & 23.4 & 31.2 & 26.7 & 34.2 & 30.4 & 39.9 & 32.8 & 42.2 & 33.1 & 42.1 & 37.0 & 46.5 \\
\hline
 6 & \multicolumn{2}{c|}{} & 21.5 & 31.6 & 24.3 & 33.9 & 27.2 & 37.2 & 30.0 & 40.8 & 33.4 & 44.2 & 34.3 & 45.1 & 36.6 & 48.6 \\
\hline
 7 & \multicolumn{2}{c|}{} & \multicolumn{2}{c|}{} & 26.0 & 38.2 & 29.0 & 40.9 & 31.9 & 43.6 & 32.2 & 44.2 & 34.9 & 46.5 & 36.9 & 49.8 \\
\hline
 8 & \multicolumn{2}{c|}{} & \multicolumn{2}{c|}{} & \multicolumn{2}{c|}{} & 29.1 & 42.9 & 31.7 & 46.1 & 34.6 & 47.9 & 35.5 & 48.3 & 37.7 & 51.5 \\
\hline
 9 & \multicolumn{2}{c|}{} & \multicolumn{2}{c|}{} & \multicolumn{2}{c|}{} & \multicolumn{2}{c|}{} & 32.9 & 48.1 & 33.9 & 48.4 & 36.8 & 50.6 & 37.6 & 52.0 \\
\hline
10 & \multicolumn{2}{c|}{} & \multicolumn{2}{c|}{} & \multicolumn{2}{c|}{} & \multicolumn{2}{c|}{} & \multicolumn{2}{c|}{} & 33.6 & 50.4 & 35.6 & 50.7 & 36.9 & 52.0 \\
\hline
11 & \multicolumn{2}{c|}{} & \multicolumn{2}{c|}{} & \multicolumn{2}{c|}{} & \multicolumn{2}{c|}{} & \multicolumn{2}{c|}{} & \multicolumn{2}{c|}{} & 38.2 & 54.5 & 38.4 & 55.0 \\
\hline
12 & \multicolumn{2}{c|}{} & \multicolumn{2}{c|}{} & \multicolumn{2}{c|}{} & \multicolumn{2}{c|}{} & \multicolumn{2}{c|}{} & \multicolumn{2}{c|}{} & \multicolumn{2}{c|}{} & 37.9 & 54.6 \\
\hline
\end{tabular}
\end{adjustbox}
\end{table}

Table~\ref{tab:av_gap} compares the accuracy of the two bounds on the lower stationary distribution: the probability-interval bound of Proposition~\ref{prop:probabilityinterval_bound}, and the bound obtained by additionally lumping states, described in Section~\ref{sec:lumpability}. We evaluate both on randomly generated functions $f \in \Delta(\X)$. For each combination of number of states $N\in \{5,\dots,12\}$ and density $\lambda\in \{2,\dots, N\}$, the table reports the relative difference between the true value $\ulpi^\T_f(f)$ and its approximation, that is,
\begin{equation}\label{eq:reldiff}
    \frac{\ulpi^\T_f(f)  - \underline{\EE}_{\Gamma}(f)}{\ulpi^\T_f(f)},
\end{equation}
averaged over $200$ independent runs. The left entry of each cell corresponds to $\Gamma = \widetilde\Upsilon$ and the right entry to $\Gamma = {\Upsilon}$. Cells with $\lambda > N$ are left empty, since the density cannot exceed the number of states.

For every density $\lambda$, the relative difference of both bounds increases with the number of states. For instance, for $\lambda = 2$, the relative difference grows from $7.0\%$ to $26.8\%$ with lumping and from $7.8\%$ to $28.3\%$ without, as $N$ goes from $5$ to $12$. For a fixed number of states $N$, the relative difference increases sharply for small densities and more slowly from roughly $\lambda = 5$ onwards.  
For $N = 12$, the relative difference of the lumped bound rises from $26.8\%$ at $\lambda = 2$ to $37.0\%$ at $\lambda = 5$, and remains between $36.6\%$ and $38.4\%$ for all larger densities.

Most importantly, the absolute improvement brought by lumping, i.e.\ the difference between the right and the left entry of a cell, ranges from $0.8$ to $16.8$ percentage points, with an average of $8.8$ percentage points over the table. This improvement grows with the density, from at most $1.7$ percentage points for $\lambda = 2$ to at least $15.1$ percentage points for $\lambda \geq 10$, whereas for a fixed density it varies little with the number of states. Lumping is therefore most beneficial for dense graphs, where the probability-interval bound performs worst. In relative terms, lumping closes between $4.4\%$ and $35.0\%$ of the gap between the probability-interval bound and the true value, and $22.2\%$ on average.

\begin{figure}[h!]
    \centering
    \includegraphics[width=\linewidth]{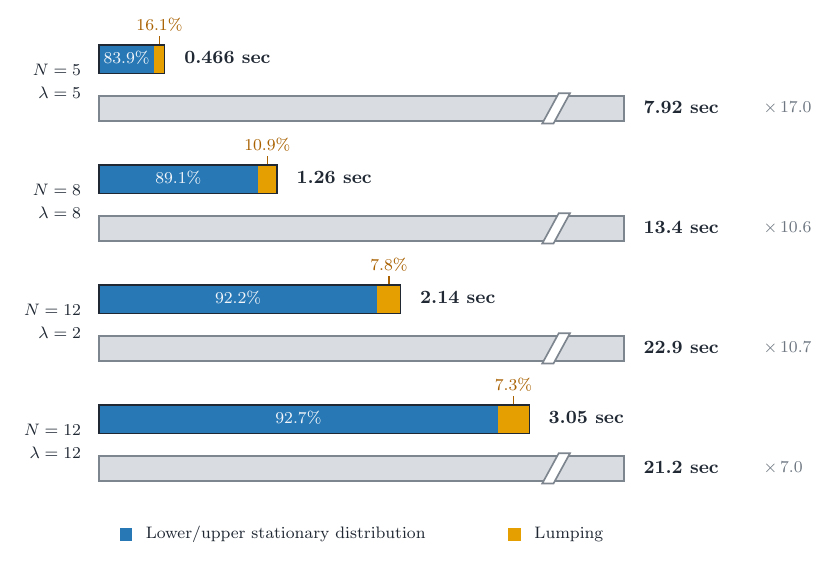}
    \caption{Average computational time required to compute the bound (coloured) and the exact value (grey) of the lower stationary distribution, for the numbers of states $N$ and densities $\lambda$ indicated on the left.
    Blue: time to compute $\ulpi^\T_x(x)$ and $\olpi^\T_x(x)$ for all $x\in \X$; Orange: time required to lump and compute $\ulpi^{\widetilde \T}_c(c)$ and $\olpi^{\widetilde \T}_c(c)$; Grey: time required for the exact computation of the lower stationary distribution. The grey bars are not drawn to scale.}
    \label{fig:proportional_bar}
\end{figure}

Although the bound remains less accurate than the exact value, it is considerably cheaper to compute. Figure~\ref{fig:proportional_bar} compares the average time required to compute the bound with the time required to compute the exact value $\ulpi^\T_f(f)$ in four settings: complete graphs with $N=\lambda = 5$, $8$ and $12$, and graphs with $N = 12$ and $\lambda = 2$. On complete graphs, the bound is obtained in $0.466$, $1.26$ and $3.05$ seconds, respectively, against $7.92$, $13.4$ and $21.2$ seconds for the exact value. On graphs with $\lambda = 2$, it is obtained in $2.14$ seconds, against $22.9$ seconds. Over these four settings, the bound is between $7.0$ and $17.0$ times faster to compute than the exact value.

Figure~\ref{fig:proportional_bar} also shows how the time required by the bound is distributed among the steps of its computation. Between $83.9\%$ and $92.7\%$ of it is spent computing $\ulpi^\T_x(x)$ and $\olpi^\T_x(x)$ for all $x\in\X$, which requires $2N$ runs of Algorithm~\ref{alg:lowstat}. 
By contrast, lumping and computing $\ulpi^{\widetilde\T}_c(c)$ and $\olpi^{\widetilde\T}_c(c)$, which only concerns the single lumped state $c$, takes a small fraction of the total time. For complete graphs, this fraction decreases from $16.1\%$ for $N = 5$ to $10.9\%$ for $N = 8$ and $7.3\%$ for $N = 12$; for $N = 12$ and $\lambda = 2$, it is $7.8\%$. More generally, over all combinations of $N$ and $\lambda$ considered in Table~\ref{tab:av_gap}, we observe that this fraction 
mainly depends on the number of states: it goes from between $16.1\%$ and $18.0\%$ for $N = 5$ to between $7.0\%$ and $7.8\%$ for $N = 12$.

These results suggest using the bound obtained from the probability intervals in $\Upsilon$ alone when the graph is sparse: for $\lambda = 2$, lumping improves it by at most $1.7$ percentage points. As $\lambda$ and $N$ increase, the relative difference of this bound grows, up to $55.0\%$ for $N = 12$, and lumping a single set of states reduces it by up to $16.8$ percentage points. This reduction grows with the density, whereas the relative cost of lumping decreases with the number of states. Lumping is therefore best suited to large and dense graphs, where it is both most effective and, in relative terms, cheapest.

Finally, the most expensive step, namely the computation of $\ulpi^\T_x(x)$ and $\olpi^\T_x(x)$ for all $x\in\X$, does not depend on the function $f$. As previously observed, these values can therefore be computed once and stored. This is particularly relevant whenever the same set of transition matrices $\T$ is used with many different functions $f\in\R^\X$, for instance to bound the lower stationary probabilities of several events, or the lower stationary expectations of several reward functions. In that case, only the lumping step and the linear program over $\widetilde{\Upsilon}$ have to be repeated for each new function, whereas the exact value has to be recomputed from scratch for every $f$.

\section{Conclusion and future work}\label{sec:conc}
A recurring theme of this work is the distinction between what is intrinsic to a set of transition matrices $\T$ and what depends on the class of processes one chooses to associate with it. Expected return times belong to the first category: their lower and upper values are the same for homogeneous, non-homogeneous and epistemic irrelevant processes, so they can be attributed to $\T$ itself rather than to a particular modelling assumption. Through the imprecise version of Kac's lemma, this robustness is inherited by the lower and upper stationary probabilities of individual states, which are exactly the reciprocals of the upper and lower expected return times. Beyond its structural interest, this identity changes the nature of the problem: an optimisation over the set of stationary distributions, which in general has no explicit description, becomes a hitting-time computation, for which efficient algorithms are available.

The same dichotomy reappears in the long-run behaviour of imprecise Markov chains. Time averages are well behaved: for an irreducible set $\T$, lower and upper Ces\`aro averages converge to the lower and upper stationary distributions, and this limit is shared by all three classes of imprecise Markov chains. Marginal distributions are more delicate. Without aperiodicity, their lower envelope may not converge at all (Example~\ref{ex:noreg_noparty}), and even when every matrix in $\T$ is regular, its limit depends on whether the dynamics are allowed to change over time (Example~\ref{ex:withreg_stilldiff}). Only for homogeneous chains does regularity guarantee that this limit coincides with the lower stationary distribution. Lower and upper stationary distributions thus emerge as the natural robust descriptors of the asymptotic behaviour of an imprecise Markov chain, whereas the limit of marginal distributions reflects the modelling assumptions as much as the model itself.

For general functions, computing the lower stationary distribution exactly remains costly, and the question becomes how much can be inferred from quantities that are cheap to obtain. Probability intervals built with the lower and upper stationary distributions of individual states provide a first answer, but they ignore all dependencies between states and can be very loose (Example~\ref{ex:badapprox}). Lumping offers a principled way to recover part of this lost structure. In the imprecise setting, lumping is always possible: rather than requiring the states in a lump to behave identically, as classical lumpability does, the lumped model simply inherits the uncertainty of all of them. 
In this sense, imprecision is not only a way of expressing ignorance about the model, but also a deliberate modelling choice, made in exchange for a smaller state space.
The price is that irreducibility may be lost, which led us to the notion of $\LL$-irreducibility and to an algorithm that checks it on a hypergraph encoding the lower reachability structure of $\T$; the reward is that every $\LL$-irreducible lumping yields valid linear constraints on the set of stationary distributions, so that the outer approximation can be refined one cut at a time.

The numerical experiments indicate that this trade-off is favourable in practice. A single lumping closes, on average, about a quarter of the gap between the probability-interval bound and the true value, and the gain tends to be largest for denser chains, precisely where the probability-interval bound is weakest. At the same time, the bound is between 7 and 17 times faster to compute than the exact value, and its most expensive part does not depend on the target function, so it can be reused across many functions on the same model.

Several directions remain open for future work. The most immediate one concerns the choice of states to lump: the rule in Eq.~\eqref{eq:rot} is a reasonable heuristic, but it is not optimal in general, as Example~\ref{ex:rot_nonopt} shows, and finding the best set of states to lump is of both theoretical and practical interest. More generally, every $\LL$-irreducible lumping yields valid constraints on the set of stationary distributions, so that several lumpings can be combined; how many and which are needed to approximate $\ulpi^\T_f(f)$ to a given accuracy is still unanswered. An even better improvement would be to develop a direct algorithm that bypasses these approximations and computes the lower and upper stationary distributions exactly and efficiently.

On the theoretical side, the limit of lower marginal distributions for non-homogeneous and general imprecise Markov chains remains to be understood: Example~\ref{ex:withreg_stilldiff} shows that it can differ from the lower stationary distribution even under regularity, and characterising it, or at least approximating it efficiently, would complete the picture of the asymptotic behaviour of imprecise Markov chains. It would also be natural to ask whether the convergence in Theorem~\ref{th:gigachad_inhomo} holds under conditions weaker than regularity, and how fast it is: the proof yields a geometric rate through the Dobrushin coefficient of $T^W$, but this rate depends on the smallest entry of $T^W$ over $\T$ and is typically pessimistic, thereby motivating a more in-depth study of the mixing times of imprecise Markov chains. 
Finally, an extension to continuous-time imprecise Markov chains appears natural: it would be valuable to define lower and upper stationary distributions for sets of rate matrices, to relate them to lower and upper expected return times, and to establish the corresponding convergence results for lower and upper time averages.

\section*{Acknowledgements}
This work has been partly supported by the PersOn project
(P21-03), which has received funding from Nederlandse Organisatie voor Wetenschappelijk Onderzoek (NWO). 

\section*{Declaration of generative AI and AI-assisted technologies in the manuscript preparation process}
During the preparation of this work, the authors used Claude Opus 5.5 to assist with drafting and revising the text. After using this tool, the authors reviewed and edited the content as needed and take full responsibility for the content of the published article.

\bibliography{refs.bib}

\end{document}